\documentclass[11pt]{article}
\usepackage[margin=1in]{geometry}
\usepackage{float}
\usepackage{tikz}
\usepackage{amsmath,amssymb,amsthm,mathrsfs,hyperref}
\hypersetup{colorlinks=true,linkcolor=blue,urlcolor=blue,pdfauthor={Yuyang Ye}}
\newtheorem{theorem}{Theorem}
\newtheorem*{informaltheorem}{Main theorem (informal)}
\newtheorem*{informalstokes}{Theorem~\ref{thm:linear} (informal)}
\newtheorem{proposition}{Proposition}[section]
\newtheorem{sectiontheorem}[proposition]{Theorem}
\newtheorem{lemma}[proposition]{Lemma}
\newtheorem{corollary}[proposition]{Corollary}
\theoremstyle{definition}
\newtheorem{definition}{Definition}[section]
\theoremstyle{remark}
\newtheorem*{remark}{Remark}
\newcommand{\Psol}{\mathbb P_\sigma}
\newcommand{\barredintegral}[2]{\ooalign{\hfil$#1\int$\hfil\cr\hfil$\scriptscriptstyle-$\hfil\cr}}
\newcommand{\fint}{\mathop{\mathpalette\barredintegral\relax}\nolimits}

\title{High-probability global existence in $H^{1/2}$\\
for 3D Navier--Stokes with transport noise}
\author{Yuyang Ye\thanks{Department of Finance and Control Sciences,
School of Mathematical Sciences, Fudan University, Shanghai 200433, China.
\textit{E-mail:} \href{mailto:yyye22@m.fudan.edu.cn}{\texttt{yyye22@m.fudan.edu.cn}}.}}
\date{}
\begin{document}
\maketitle

\begin{abstract}
We consider the 3D stochastic Navier--Stokes equations with transport noise
and initial data in the critical space
$H^{1/2}_\sigma(\mathbb T^3)$.
The strong solution is global
with high probability when the transport noise has sufficiently large
intensity and sufficiently high frequency. The key step is a critical
$L^5$ estimate for the stochastic Stokes equation that is uniform in the
noise frequency. We prove this estimate by interpolating between the energy
bound and a subcritical estimate obtained by parabolic rescaling.
\end{abstract}


\section{Introduction}\label{sec:intro}
We study global existence for the three-dimensional Navier--Stokes
equations with random transport noise on the torus $\mathbb T^3=\mathbb R^3/\mathbb Z^3$:
\begin{equation}\label{eq:ns}
 \left\{\begin{aligned}
  &du = \bigl[\Delta u-(u\cdot\nabla)u-\nabla p\bigr]\,dt
       +\sqrt{\mu}\sum_j
         \bigl[(b_j\cdot\nabla)u-\nabla\widetilde p_j\bigr]\circ dW_t^j,\\
  &\nabla\cdot u=0,\qquad (t,x)\in(0,\infty)\times\mathbb T^3,\\
  &u(0,x)=u_0(x),\qquad x\in\mathbb T^3,
 \end{aligned}\right.
\end{equation}
where $u\colon [0,\infty)\times\Omega\times\mathbb T^3\to\mathbb R^3$
is the velocity, and
$p,\widetilde p_j\colon [0,\infty)\times\Omega\times\mathbb T^3\to\mathbb R$
are the drift and noise pressures, respectively.
The smooth transport fields $b_j$ are defined in Section~\ref{subsec:noise-solutions}.
Writing $\widehat b_j(k)$ for the Fourier coefficient of $b_j$ at frequency
$k\in\mathbb Z^3$, we have
\begin{equation}\label{eq:transport-shell}
 \nabla\cdot b_j=0,\qquad
 \operatorname{supp}\widehat b_j\subseteq\{k\in\mathbb Z^3:N\le |k|\le 2N\}.
\end{equation}
The processes $(W^j)_j$ are independent standard real Brownian motions on a
filtered probability space $(\Omega,\mathcal F,(\mathcal F_t)_{t\ge0},\mathbb{P})$.
The symbol $\circ$ denotes Stratonovich integration, and $\mu>0$ is the noise
intensity.
Throughout the paper, the initial velocity $u_0$ is divergence free and has spatial mean zero:
\[
 \nabla\cdot u_0=0,\qquad \int_{\mathbb T^3}u_0(x)\,dx=0
 \qquad \mathbb P\text{-a.s.}
\]

We consider initial velocities $u_0$ in the critical space $H^{1/2}_\sigma(\mathbb T^3)$.
Recall the deterministic Navier--Stokes equations on $\mathbb R^3$,
\[
 \left\{\begin{aligned}
 &\partial_t u+(u\cdot\nabla)u+\nabla p=\Delta u,\\
 &\nabla\cdot u=0.
 \end{aligned}\right.
\]
If $u$ solves this system with initial velocity $u_0$, then for each
$\lambda>0$ the rescaled velocity
\[
 u_\lambda(t,x)=\lambda u(\lambda^2t,\lambda x)
\]
solves the same equations on $\mathbb R^3$ with initial velocity
$u_{0,\lambda}(x)=\lambda u_0(\lambda x)$.
The space $\dot H^{1/2}(\mathbb R^3)$ is called critical because its norm
is invariant under this scaling, that is,
\[
 \|u_{0,\lambda}\|_{\dot H^{1/2}}
 =\|u_0\|_{\dot H^{1/2}}
 \qquad\text{for every }\lambda>0 .
\]
The theory of Fujita and Kato \cite{Fujita+Kato1964} gives local strong
solutions for $H^{1/2}$ data and global solutions when the critical norm
$\|u_0\|_{\dot H^{1/2}}$ is sufficiently small.
For the unforced deterministic system, global existence of strong solutions
for $H^{1/2}$ data of arbitrary size remains open.

For the stochastic system \eqref{eq:ns}, our main result
(Theorem~\ref{thm:nonlinear}) can be stated informally as follows.

\begin{informaltheorem}
Let $u_0\in H^{1/2}(\mathbb T^3)$ be deterministic. Then there exists a
noise intensity $\mu>0$ such that the strong solution of \eqref{eq:ns}
is global with probability tending to one as the frequency parameter $N$
in \eqref{eq:transport-shell} tends to infinity.
\end{informaltheorem}

Transport noise models the effect of small-scale turbulent motions on the paths
of fluid particles. In the stochastic flow model of Mikulevicius and
Rozovskii \cite{Mikulevicius+Rozovskii2004}, the position $\phi_t(x)$
of a fluid particle initially at $x$ satisfies
\[
 d\phi_t(x)=u(t,\phi_t(x))\,dt
   +\sqrt{\mu}\sum_j b_j(\phi_t(x))\circ dW_t^j,\qquad \phi_0(x)=x,
\]
where $u(t,\phi_t(x))$ is the particle's drift velocity, and the stochastic
term describes fluctuations in its position.
On the unit torus, the frequencies $k$ in \eqref{eq:transport-shell}
correspond to wavelengths $1/|k|$ of order $1/N$. See
\cite{Bensoussan+Temam1973} for early work on stochastic forcing and
\cite{Brzezniak+Capinski+Flandoli1991,Memin2014,Flandoli+Pappalettera2021}
for stochastic models of small-scale fluid motion.

In two dimensions, Brze\'zniak, Capi\'nski and Flandoli
\cite{Brzezniak+Capinski+Flandoli1992} proved existence and uniqueness for
the stochastic Navier--Stokes equations with multiplicative noise and small
initial data. For transport noise on $\mathbb R^3$, Mikulevicius and Rozovskii
established local well-posedness in $W^{1,p}$, $p>3$
\cite{Mikulevicius+Rozovskii2004}, and constructed global martingale solutions
for finite-energy data \cite{Mikulevicius+Rozovskii2005}. For martingale
solutions on possibly unbounded domains, see \cite{Brzezniak+Motyl2013}.
Hofmanov\'a, Leahy and Nilssen \cite{Hofmanova+Leahy+Nilssen2019} constructed
global weak solutions on $\mathbb T^2$ and $\mathbb T^3$ for rough transport noise.

Local well-posedness in critical Besov spaces was established by Du and
Zhang \cite{Du+Zhang2020} for multiplicative noise on $\mathbb R^d$ and by
Agresti and Veraar \cite{Agresti+Veraar2024a} for transport noise on the torus.
Agresti and Veraar also obtained existence up to any prescribed time
$T<\infty$ with probability at least $1-\varepsilon$ under a smallness
condition depending on $T$ and $\varepsilon$.
Ayd{\i}n, Kukavica and Xu \cite{Aydin+Kukavica+Xu2026} constructed
local strong solutions for initial data of arbitrary size in $L^3$ or
$H^{1/2}$ with Lipschitz multiplicative noise. For small $H^{1/2}$ data,
they proved global existence with high probability when the Lipschitz
constant is sufficiently small \cite{Aydin+Kukavica+Xu2025}.
Ayd{\i}n and Xu \cite{Aydin+Xu2025} obtained the same conclusion for
It\^o transport noise with a sufficiently small transport operator.
For $H^{1/2}$ data of arbitrary size, Hong, Li and Liu \cite{Hong+Li+Liu2025}
proved global well-posedness for a model combining transport noise with
an additional nonlocal turbulent forcing.

Transport noise alone can have a regularizing effect. Flandoli, Gubinelli
and Priola showed that it can restore uniqueness for linear transport
equations with H\"older drifts \cite{Flandoli+Gubinelli+Priola2010} and
almost surely prevent collisions of initially distinct point vortices in
two dimensions \cite{Flandoli+Gubinelli+Priola2011}. In the high-frequency
limit, transport noise can give rise to an effective diffusion
\cite{Galeati2020,Flandoli+Galeati+Luo2021}. Flandoli and Luo
\cite{Flandoli+Luo2021} used this mechanism to prove global existence with
high probability for the three-dimensional Navier--Stokes equations with
noise acting on the vorticity.

For noise acting on the velocity, Agresti obtained global existence with
high probability for hyperviscous dissipation $(-\Delta)^\gamma$, $\gamma>1$
\cite{Agresti2024}, and subsequently for the usual viscosity
\cite{Agresti2026}. In the latter case, the noise can be chosen uniformly
over bounded balls in subcritical Besov spaces. We treat each fixed
$u_0\in H^{1/2}_\sigma(\mathbb T^3)$ of arbitrary size.

We first approximate $u_0$ by smooth initial data. For each approximation,
we use the homogenization argument in the subcritical setting to prove
global existence with high probability. However, the subcritical Besov
norms of these approximations may grow without bound. The main difficulty
is therefore to establish stability in the critical space. This requires
an $L^5$ estimate for the stochastic Stokes equation at the endpoint
excluded by the strict scaling condition in \cite[Theorem 9.2]{Agresti2026}.
In Theorem~\ref{thm:linear}, we obtain this estimate uniformly in the
noise frequency $N$ and the time horizon $T$.
We first establish a subcritical $L^6$ estimate that is also uniform
in the period $R\ge1$ of the torus. After rescaling to the unit torus,
we interpolate the resulting estimate with the classical energy bound.

Section~\ref{sec:main} states our main result (Theorem~\ref{thm:nonlinear})
and outlines its proof.
Section~\ref{sec:local-lifetimes} establishes local well-posedness in
the critical space $H^{1/2}_\sigma$ and the $L^5$ blow-up criterion.
Section~\ref{sec:scale} derives a uniform $L^6$ estimate for the
stochastic Stokes equation.
Section~\ref{sec:critical-stokes} uses real interpolation and time
localization to prove the critical $L^5$ estimate.
Section~\ref{sec:rough-data} combines homogenization for smooth data
with $L^5$ stability to prove the main result.

\section{Main results and proof strategy}\label{sec:main}
\subsection{Main result}\label{subsec:noise-solutions}
We first define the transport fields $b_j$ in \eqref{eq:ns}.
For each integer $N\ge1$, let
\[
 K_N=\{k\in\mathbb Z^3:N\le |k|\le 2N\}
\]
be the frequency shell. For $a>0$, we define the normalized weights by
\begin{equation}\label{eq:fourier-weights}
 \theta_k^N=
 \frac{|k|^{-a}\mathbf 1_{K_N}(k)}
      {\bigl(\sum_{\ell\in K_N}|\ell|^{-2a}\bigr)^{1/2}},
 \qquad k\in\mathbb Z^3\setminus\{0\},\quad
 \sum_{k\in K_N}(\theta_k^N)^2=1 .
\end{equation}
We partition $K_N$ into $K_N^+$ and $-K_N^+$, where
\[
 K_N^+
 :=\{k\in K_N:k_1>0\}
 \cup\{k\in K_N:k_1=0,\ k_2>0\}
 \cup\{k\in K_N:k_1=k_2=0,\ k_3>0\}.
\]
Thus $K_N^+$ contains exactly one element of each pair $\{k,-k\}$ in $K_N$.
For each $k\in K_N^+$, choose an orthonormal basis $(e_{k,1},e_{k,2})$
of $k^\perp$. For $\alpha\in\{1,2\}$, the transport fields are defined by
\begin{equation}\label{eq:real-transport-fields}
 \left\{
 \begin{aligned}
 b_{k,\alpha,\cos}(x)&=\sqrt{6}\,\theta_k^N e_{k,\alpha}\cos(2\pi k\cdot x),\\
 b_{k,\alpha,\sin}(x)&=\sqrt{6}\,\theta_k^N e_{k,\alpha}\sin(2\pi k\cdot x).
 \end{aligned}
 \right.
\end{equation}
We write $b_j=b_{k,\alpha,q}$ for $j=(k,\alpha,q)$ with $q\in\{\cos,\sin\}$.
For the normalized weights in \eqref{eq:fourier-weights}, the transport
fields satisfy the covariance identity
\[
 \sum_j b_j(x)\otimes b_j(x)
 =3\sum_{k\in K_N}(\theta_k^N)^2
   \left(I-\frac{k\otimes k}{|k|^2}\right)
 =2I,\qquad x\in\mathbb T^3.
\]
See \cite[(3.8)]{Agresti2026} for more details.

For the complex Fourier representation of this noise,
see \cite[Section 2]{Flandoli+Luo2021} and \cite[(3.5), (3.11)]{Agresti2026}.

Since $e_{k,\alpha}\perp k$ and $K_N$ is finite for each fixed $N$,
the smooth fields $b_j$ satisfy
\[
 \nabla\cdot b_j=0\quad\text{for all }j,\qquad
 \sum_j\|b_j\|_{H^2(\mathbb T^3;\mathbb R^3)}^2<\infty .
\]

Let $\Psol$ denote the $L^2$-orthogonal projection onto divergence-free
vector fields on $\mathbb T^3$. For $v\in L^2(\mathbb T^3;\mathbb R^3)$,
\[
 \widehat{\Psol v}(k)=
 \begin{cases}
 \displaystyle\left(I-\frac{k\otimes k}{|k|^2}\right)\widehat v(k),
     & k\in\mathbb Z^3\setminus\{0\},\\
 \widehat v(0), & k=0.
 \end{cases}
\]
We write $B_j u=\Psol\big((b_j\cdot\nabla)u\big)$ for simplicity.
With the It\^o correction and the Leray projection, equation~\eqref{eq:ns}
can be written as
\begin{equation}\label{eq:ns-ito-projected}
 du=\Bigl[\Delta u-\Psol\big(\nabla\cdot(u\otimes u)\big)+\tfrac{\mu}{2}\sum_j B_j^2u\Bigr]\,dt+\sqrt{\mu}\sum_j B_j u\,dW^j,\qquad u(0)=u_0 .
\end{equation}

For $s\in\mathbb R$, the divergence-free Sobolev space on $\mathbb T^3$ is
\[
 H^s_\sigma(\mathbb T^3)
 =\bigl\{v\in H^s(\mathbb T^3;\mathbb R^3):
          k\cdot\widehat v(k)=0\ \text{for every }k\in\mathbb Z^3\bigr\},
\]
with the norm given by
\[
 \|v\|_{H^s_\sigma}^2
 =\sum_{k\in\mathbb Z^3}(1+4\pi^2|k|^2)^s\,|\widehat v(k)|^2.
\]
We now give the standard definition of a maximal local strong solution
in the critical space $H^{1/2}_\sigma$, starting with the notion of an
announcing sequence.

\begin{definition}[Announcing sequence, {\cite[Definition B.4]{Brzezniak+Maurelli+Schmeding2026}}]\label{def:announcing}
Let $\tau$ be a $[0,\infty]$-valued stopping time with $\mathbb{P}(\tau>0)=1$.
A sequence of stopping times $(\tau_m)_{m\ge1}$ is called an
\emph{announcing sequence} for $\tau$ if
\[
 \tau_m<\tau\ \text{for every }m\ge1
 \quad\text{and}\quad \tau_m\uparrow\tau,\qquad \mathbb{P}\text{-a.s.}
\]
\end{definition}
If $(\tau_m)$ announces $\tau$, then $(\tau_m\wedge m)$ is an announcing
sequence of bounded stopping times for $\tau$.

\begin{definition}[Local strong solution in $H^{1/2}$]\label{def:local-strong}
A pair $(u,\tau)$ is a local strong solution of \eqref{eq:ns} with
initial datum $u_0$ if the following conditions hold.
\begin{enumerate}
\item[(i)] The lifetime $\tau$ is a stopping time with $\mathbb P(\tau>0)=1$ and
has an announcing sequence $(\tau_m)$ of bounded stopping times
in the sense of Definition~\ref{def:announcing}.
\item[(ii)] $u$ is progressively measurable on $[0,\tau)$.
\item[(iii)] $\mathbb{P}$-a.s., for all $m\ge1$, we have
\[
 u\in L^2(0,\tau_m;H^{3/2}_\sigma)\cap C([0,\tau);H^{1/2}_\sigma).
\]
\item[(iv)] $\mathbb{P}$-a.s., for every $m\ge1$, the following identity
holds in $H^{-1/2}_\sigma$ for all $t\in[0,\tau_m]$.
\[
 u(t)=u_0+\int_0^t\!\Bigl[\Delta u-\Psol\big(\nabla\cdot(u\otimes u)\big)+\tfrac{\mu}{2}\sum_j B_j^2u\Bigr]\,ds+\sqrt{\mu}\sum_j\int_0^t B_j u\,dW^j.
\]
\end{enumerate}
The solution is \emph{unique and maximal} if every local strong solution
$(v,\sigma)$ with the same datum $u_0$ and Brownian motions $W=(W^j)_j$ satisfies,
$\mathbb P$-a.s., $\sigma\le\tau$ and $v(t)=u(t)$ for all $t<\sigma$.
\end{definition}

For each $N\ge1$, let $(u,\tau_N)$ be the maximal local strong solution
of \eqref{eq:ns} with initial datum $u_0$ and lifetime $\tau_N=\tau_N(u_0)$.
If $u_0$ is divergence free and has spatial mean zero, then $u$ retains
both properties. More precisely, $\mathbb P$-a.s., for all $0\le t<\tau_N$,
\[
 \nabla\cdot u(t)=0,\qquad
 \int_{\mathbb T^3}u(t,x)\,dx=\int_{\mathbb T^3}u_0(x)\,dx=0.
\]

We now state our main result on global existence with high probability.

\begin{theorem}[Global strong solutions for critical data under transport noise]\label{thm:nonlinear}
Fix the exponent $a>0$ in \eqref{eq:fourier-weights}. Suppose that the
initial velocity $u_0$ is deterministic and satisfies
\[
 u_0\in H^{1/2}_\sigma(\mathbb T^3),
 \qquad \int_{\mathbb T^3}u_0(x)\,dx=0.
\]
Then there exists a noise intensity $\mu>0$, depending only on
$\|u_0\|_{\dot H^{1/2}}$, such that the unique maximal local strong
solution $(u^N,\tau_N(u_0))$ of \eqref{eq:ns} is global in time with
high probability. More precisely, for every $\varepsilon>0$ there
exists an integer $N_0=N_0(u_0,\varepsilon,\mu,a)$ such that
\begin{equation}\label{eq:global-probability}
 \mathbb{P}\{\tau_N(u_0)=\infty\}>1-\varepsilon
 \qquad\text{for all }N\ge N_0.
\end{equation}
\end{theorem}

\begin{remark}
Agresti \cite{Agresti2026} chooses the noise uniformly on bounded balls
in subcritical Besov spaces. In Theorem~\ref{thm:nonlinear}, we can choose
$\mu$ uniformly on bounded balls in $H^{1/2}_\sigma(\mathbb T^3)$.
In our proof, the frequency threshold $N_0$ depends on the cutoff needed
to make the Fourier tail of $u_0$ small in $H^{1/2}$.

For $M>0$, it remains unclear whether there exists an integer
$N_0=N_0(M,a,\varepsilon,\mu)$ such that, for every deterministic,
mean-zero $v_0\in H^{1/2}_\sigma(\mathbb T^3)$ with
$\|v_0\|_{H^{1/2}}\le M$,
\[
 \mathbb P\{\tau_N(v_0)=\infty\}>1-\varepsilon
 \qquad\text{for all }N\ge N_0.
\]
\end{remark}

\subsection{Proof strategy}\label{subsec:strategy}
Write $D_T=(0,T)\times\mathbb T^3$. We first prove that, for each $N$,
equation~\eqref{eq:ns} with initial velocity $u_0$ has a unique maximal
local strong solution $(u^N,\tau_N)$ satisfying the following $L^5$
blow-up criterion (see Theorem~\ref{thm:local-solution}
and Proposition~\ref{prop:serrin}).
\[
 \tau_N<\infty
 \quad\Longrightarrow\quad
 \lim_{T\uparrow\tau_N}\|u^N\|_{L^5(D_T)}=\infty,
 \qquad\mathbb P\text{-a.s.}
\]

To estimate the probability of blow-up, we approximate $u_0$ by its
Fourier truncations
\[
 (P_{\le K}u_0)(x)=\sum_{0<|k|\le K}\widehat u_0(k)e^{2\pi i k\cdot x}.
\]
Let $u_K^N$ be the maximal local strong solution of \eqref{eq:ns} with
initial velocity $P_{\le K}u_0$, driven by the same Brownian motions as $u^N$.

For each fixed $K$, we use homogenization to obtain a global $L^5$ bound
for $u_K^N$ with high probability.
We compare $u_K^N$ with the solution $v_K$ to the deterministic
Navier--Stokes equations
\begin{equation}\label{eq:det-comparison}
 \partial_t v_K+\Psol\big(\nabla\cdot(v_K\otimes v_K)\big)=\nu\Delta v_K,
 \qquad v_K(0)=P_{\le K}u_0.
\end{equation}
We choose $\mu$ so that
\[
 \nu:=1+3\mu/5\ge c_*\|u_0\|_{\dot H^{1/2}}
\]
for some sufficiently large constant $c_*>0$. The deterministic
small-data theory (see Lemma~\ref{lem:det-comparison}) then gives
\[
 \sup_K\|v_K\|_{L^5(D_\infty)}
 \le C\nu^{-1/5}\|u_0\|_{\dot H^{1/2}}=:B.
\]
Combining this bound with the homogenization argument in
\cite[Section 10]{Agresti2026}, we show that
\begin{equation}\label{eq:smooth-good-overview}
 \lim_{N\to\infty}\mathbb P(\Omega_{K,N}^{\mathrm{glob}})=1
 \qquad\text{for each }K\in\mathbb N,
\end{equation}
where
\[
 \Omega_{K,N}^{\mathrm{glob}}
 :=\bigl\{\tau_N(P_{\le K}u_0)=\infty,\quad
          \|u_K^N\|_{L^5(D_\infty)}\le B+1\bigr\}.
\]
See Lemma~\ref{lem:smooth-global} for details.

Set the stopping level $\Lambda=2(B+1)$. On $\Omega_{K,N}^{\mathrm{glob}}$, we have
$\|u_K^N\|_{L^5(D_\infty)}\le \Lambda/2$. If $u^N$ blows up, then the
blow-up criterion gives $\|u^N\|_{L^5(D_\rho)}=\Lambda$ for some stopping
time $\rho<\tau_N(u_0)$. Hence, on
$\Omega_{K,N}^{\mathrm{glob}}\cap\{\tau_N(u_0)<\infty\}$,
\begin{equation}\label{eq:stopped-error-lower}
 \|u^N-u_K^N\|_{L^5(D_\rho)}\ge \Lambda/2 .
\end{equation}

It suffices to control $w:=u^N-u_K^N$ up to $\rho$ uniformly in $N$.
Since both solutions are driven by the same noise, $w$ solves the
stochastic Stokes equation
\begin{equation}\label{eq:stokes-operators}
 dw=(\Delta w+\Psol(\nabla\cdot f))\,dt
       +\sqrt{\mu}\sum_j B_j w\circ dW^j,\qquad w(0)=w_0 ,
\end{equation}
with $w_0=u_0-P_{\le K}u_0$ and $f=u_K^N\otimes u_K^N-u^N\otimes u^N$.
H\"older's inequality gives
\[
 \|f\|_{L^{5/2}(D_\rho)}
 \le \bigl(\|u^N\|_{L^5(D_\rho)}+\|u_K^N\|_{L^5(D_\rho)}\bigr)
       \|w\|_{L^5(D_\rho)} .
\]
This inequality motivates the following critical Stokes estimate.

\begin{informalstokes}
Fix $\mu,a>0$. For $N\ge1$ and $0<T\le\infty$, the solution of
\eqref{eq:stokes-operators} with
deterministic mean-zero initial velocity $w_0$ and progressively
measurable forcing tensor $f$ satisfies
\[
 \|w\|_{L^5(\Omega\times D_T)}
 \le C\bigl(\|w_0\|_{H^{1/2}}
       +\|f\|_{L^5(\Omega;L^{5/2}(D_T))}\bigr),
\]
where the constant $C=C(\mu,a)$ is independent of $N$ and $T$.
\end{informalstokes}

The proof relies on real interpolation between the energy bound and a
uniform subcritical $L^6$ estimate obtained by parabolic rescaling in
Section~\ref{sec:scale}. See Section~\ref{sec:critical-stokes} for details.
Applying Theorem~\ref{thm:linear}, we obtain the $L^5$ stability estimate
\begin{equation}\label{eq:stability-overview}
 \mathbb E\|u^N-u_K^N\|_{L^5(D_\rho)}^5
 \le C^5\|u_0-P_{\le K}u_0\|_{H^{1/2}}^5 ,
\end{equation}
where the constant $C=C(\mu,a,\Lambda)$ is independent of $N$ and $K$
(see Lemma~\ref{lem:stopped-stability}).

Using the lower bound \eqref{eq:stopped-error-lower}, Markov's inequality
and the stability estimate \eqref{eq:stability-overview}, we obtain
\[
 \mathbb P\{\tau_N(u_0)<\infty\}
 \le \mathbb P(\Omega\setminus\Omega_{K,N}^{\mathrm{glob}})
    +\left(\frac{2C}{\Lambda}\right)^5
      \|u_0-P_{\le K}u_0\|_{H^{1/2}}^5 .
\]
Theorem~\ref{thm:nonlinear} follows by first letting $N\to\infty$
and then $K\to\infty$.
Section~\ref{sec:rough-data} gives the details.

\subsection{Notation}\label{subsec:notation}
We use $C$ for a positive constant that may change from line to line.
We write $C=C(\mu,a)$ to indicate that $C$ may depend only on $\mu$ and $a$.

\paragraph{Spatial norms and operators.}
We write $(\cdot,\cdot)_2$ for the spatial $L^2$ inner product and
$\|u(t)\|_p$ for the spatial $L^p$ norm of $u(t,\cdot)$. We use the
Euclidean norm for vectors and the Frobenius norm for tensors.
For two tensors $f$ and $h$, we write
\[
 f:h=\sum_{i,k=1}^3 f_{ik}h_{ik}.
\]
For $u\in L^1(\mathbb T^3)$, we write
\[
 \widehat u(k)=\int_{\mathbb T^3}u(x)e^{-2\pi i k\cdot x}\,dx,
 \qquad k\in\mathbb Z^3 .
\]
For $s\in\mathbb R$, we equip the homogeneous Sobolev space
$\dot H^s(\mathbb T^3)$ of mean-zero fields with the norm
\[
 \|u\|_{\dot H^s}=\|(-\Delta)^{s/2}u\|_2.
\]
In particular, we write
\[
 \dot H^{1/2}_\sigma(\mathbb T^3)
 :=\bigl\{u\in H^{1/2}_\sigma(\mathbb T^3):\widehat u(0)=0\bigr\}.
\]
On this space, the $\dot H^{1/2}$ and $H^{1/2}$ norms are equivalent.

Let $h$ be a distribution on a torus with spatial mean zero, i.e.,
$\langle h,1\rangle=0$. We denote by $p=\Delta^{-1}h$ the unique
periodic solution of
\[
 \Delta p=h,\qquad \langle p,1\rangle=0.
\]
On $\mathbb T^3$, this is equivalent to prescribing the Fourier coefficients
\[
 \widehat p(0)=0,\qquad
 \widehat p(k)=-\frac{\widehat h(k)}{4\pi^2|k|^2}
 \quad\text{for }k\in\mathbb Z^3\setminus\{0\}.
\]
For vector-valued $h$, we apply $\Delta^{-1}$ componentwise.

For a vector field $v$ and a tensor field $h$, we use the conventions
\[
 (\nabla v)_{ik}=\partial_k v_i,\qquad
 (\nabla\cdot h)_i=\sum_{k=1}^3\partial_k h_{ik},
 \qquad
 \nabla^2:h=\sum_{i,k=1}^3\partial_i\partial_k h_{ik}.
\]

\paragraph{Spacetime domains and mixed norms.}
For a time interval $I$, set $D_I=I\times\mathbb T^3$ and write
$D_T=D_{(0,T)}$ for $0<T\le\infty$. If $I$ is random, we interpret
norms on $D_I$ pathwise. In particular, for a stopping time $\tau$,
$D_\tau(\omega)=(0,\tau(\omega))\times\mathbb T^3$.

For a Banach space $X$, we write $u\in C_{\mathrm{loc}}([0,\infty);X)$
if, for all $0<T<\infty$, $u|_{[0,T]}\in C([0,T];X)$.
We use $L^p_\omega X$ as shorthand for $L^p(\Omega;X)$.
For a scalar random variable $Y$, we write
$\|Y\|_{L^6_\omega}=(\mathbb E|Y|^6)^{1/6}$.
For a spacetime domain $D$ and $1\le p,q<\infty$, set
\[
 L^p_\omega L^q_{t,x}(D):=L^p(\Omega;L^q(D)),\qquad
 \|f\|_{L^p_\omega L^q_{t,x}(D)}
 =\bigl(\mathbb E\|f\|_{L^q(D)}^p\bigr)^{1/p}.
\]
We denote by $L^p_{\mathcal F}(\Omega;L^q(D_T))$ the subspace of
$L^p(\Omega;L^q(D_T))$ consisting of fields that admit a progressively
measurable representative with respect to $(\mathcal F_t)_{t\ge0}$.
Throughout the paper, all stochastic processes are assumed to be
progressively measurable unless otherwise stated.

\paragraph{Local averages and normalized norms.}
Let $Q=I\times B$, where $I\subset\mathbb R$ is a bounded interval of
positive length and $B\subset\mathbb R^3$ is an open ball.
For $h\in L^1(Q)$ and almost every $s\in I$, we denote the spatial mean by
\[
 \langle h\rangle_B(s):=\fint_B h(s,y)\,dy
 =\frac{1}{|B|}\int_B h(s,y)\,dy .
\]
An underline indicates integration with respect to normalized measure.
For $E\in\{I,B,Q\}$, we write
\[
 \|h\|_{\underline L^p(E)}
 :=\left(\fint_E |h|^p\right)^{1/p}
 =|E|^{-1/p}\|h\|_{L^p(E)},\qquad 1\le p<\infty .
\]
For $g\in H^{-1}(B)$, we use the corresponding dual norm
\[
 \|g\|_{\underline H^{-1}(B)}
 :=\sup_{0\ne\varphi\in H^1_0(B)}
   \frac{|B|^{-1}|\langle g,\varphi\rangle|}
        {\|\nabla\varphi\|_{\underline L^2(B)}} ,
\]
where $\langle g,\varphi\rangle$ denotes the dual pairing between
$H^{-1}(B)$ and $H^1_0(B)$. In particular, if $g\in L^2(B)$, then
\[
 \frac{1}{|B|}\langle g,\varphi\rangle
 =\fint_B g(y)\varphi(y)\,dy
 \qquad\text{for all }\varphi\in H^1_0(B).
\]

\paragraph{Real interpolation.}
For a compatible Banach couple $(X_0,X_1)$ and $t>0$, set
\[
 \begin{aligned}
 K(t,f;X_0,X_1)
 &:=\inf_{f=f_0+f_1}\bigl(\|f_0\|_{X_0}+t\|f_1\|_{X_1}\bigr),
 && f\in X_0+X_1,\\
 J(t,g;X_0,X_1)
 &:=\max\{\|g\|_{X_0},t\|g\|_{X_1}\},
 && g\in X_0\cap X_1,
 \end{aligned}
\]
where the infimum is over all decompositions with $f_i\in X_i$.
For $0<\theta<1$ and $1\le q<\infty$, the real interpolation space
$(X_0,X_1)_{\theta,q}$ consists of all $f\in X_0+X_1$ for which
\[
 \|f\|_{(X_0,X_1)_{\theta,q}}
 :=\left(\int_0^\infty
       \bigl[t^{-\theta}K(t,f;X_0,X_1)\bigr]^q\,\frac{dt}{t}\right)^{1/q}<\infty .
\]
In Lemma~\ref{lem:real-interpolation} we use the equivalent discrete
$J$-norm \cite[Chapter 3]{Bergh+Lofstrom1976},
\[
 \|f\|_{(X_0,X_1)_{\theta,q}}
 \simeq
 \inf_{f=\sum_{k\in\mathbb Z}g_k}
 \left(\sum_{k\in\mathbb Z}
       \bigl[2^{-k\theta}J(2^k,g_k;X_0,X_1)\bigr]^q\right)^{1/q},
\]
where $g_k\in X_0\cap X_1$ and the series converges to $f$ in $X_0+X_1$.
We identify interpolation spaces up to equivalence of norms.

\paragraph{Lorentz spaces.}
For $1<s<\infty$ and $1\le q<\infty$, the Lorentz space $L^{s,q}(D)$
consists of all measurable fields $h$ on $D$ with finite quasi-norm
\[
 \|h\|_{L^{s,q}(D)}
 :=\left(s\int_0^\infty \lambda^{q-1}
       \bigl|\{z\in D:|h(z)|>\lambda\}\bigr|^{q/s}\,d\lambda\right)^{1/q}.
\]
Since $L^{s,s}(D)=L^s(D)$ and $L^{s,q_0}(D)\hookrightarrow L^{s,q_1}(D)$
for $q_0<q_1$, we have in particular
\[
 L^{5/2}(D)\hookrightarrow L^{5/2,5}(D),
 \qquad L^{5,5}(D)=L^5(D).
\]

\section{Maximal local solution}\label{sec:local-lifetimes}
\subsection{Local well-posedness in $H^{1/2}$}
Fix $N\ge1$ and $\mu>0$. Let $u_0$ be an
$\mathcal F_0$-measurable $H^{1/2}_\sigma(\mathbb T^3)$-valued
mean-zero initial velocity.
We define the maps $\mathcal A_N,F\colon H^{3/2}_\sigma\to H^{-1/2}_\sigma$
and $\mathcal B_N\colon H^{3/2}_\sigma\to\ell^2(H^{1/2}_\sigma)$ by
\[
 \mathcal A_N v=-\Delta v-\tfrac{\mu}{2}\sum_j B_j^2v,\qquad
 F(v)=-\Psol((v\cdot\nabla)v),\qquad \mathcal B_N v=\sqrt{\mu}\,(B_jv)_j.
\]
For each fixed $N$, the transport fields $b_j$ are smooth and finite
in number, so $\mathcal A_N$ and $\mathcal B_N$ are well-defined
bounded linear operators.
Thus, equation~\eqref{eq:ns-ito-projected} can be written as
\begin{equation}\label{eq:ns-variational}
 du+\mathcal A_N u\,dt=F(u)\,dt+\sqrt{\mu}\sum_j B_j u\,dW^j.
\end{equation}
We use the variational framework of Agresti and Veraar
\cite[Theorem 3.3]{Agresti+Veraar2024b}. In Appendix~\ref{app:variational-solutions},
we show that the maximal variational solution coincides with the maximal
local strong solution in Definition~\ref{def:local-strong}.

\begin{sectiontheorem}[Local well-posedness in $H^{1/2}$]\label{thm:local-solution}
Equation~\eqref{eq:ns} admits a unique maximal local strong solution $(u,\tau_N)$.
\end{sectiontheorem}

\begin{proof}
Consider the Hilbert triple
\[
 (V,H,V^*)=(H^{3/2}_\sigma,H^{1/2}_\sigma,H^{-1/2}_\sigma),
\]
with duality pairing $\langle\cdot,\cdot\rangle$ induced by the
$H^{1/2}_\sigma$ inner product. Set $J=(I-\Delta)^{1/2}$. For smooth $f,v$, we have
\[
 \langle f,v\rangle=(f,Jv)_2.
\]
To apply \cite[Theorem 3.3]{Agresti+Veraar2024b} to \eqref{eq:ns-variational},
it suffices to verify the coercivity condition
\begin{equation}\label{eq:coercivity}
 \langle\mathcal A_N v,v\rangle-\tfrac12\|\mathcal B_N v\|_{\ell^2(H^{1/2}_\sigma)}^2
 \ge \tfrac12\|v\|_{H^{3/2}}^2-C\|v\|_{H^{1/2}}^2,
 \quad \forall v\in H^{3/2}_\sigma,
\end{equation}
where the constant $C=C(\mu,N)$. We also verify that $F$ satisfies the
following growth and local Lipschitz bounds for all $v,w\in H^1_\sigma$.
\begin{equation}\label{eq:nonlinear-lipschitz}
 \left\{
 \begin{aligned}
 &\|F(v)\|_{H^{-1/2}}\le C\|v\|_{H^1}^2,\\
 &\|F(v)-F(w)\|_{H^{-1/2}}
 \le C(\|v\|_{H^1}+\|w\|_{H^1})\|v-w\|_{H^1}.
 \end{aligned}
 \right.
\end{equation}

We first prove \eqref{eq:coercivity} for $v\in C_c^\infty(\mathbb T^3;\mathbb R^3)$
with $\nabla\cdot v=0$.
Since $\nabla\cdot b_j=0$, we have
\[
 \langle\mathcal A_N v,v\rangle-\tfrac12\|\mathcal B_N v\|_{\ell^2(H^{1/2}_\sigma)}^2
 =\|\nabla v\|_{H^{1/2}}^2+\tfrac{\mu}{2}\sum_j(B_jv,(B_jJ-JB_j)v)_2 .
\]

Since $b_j$ is smooth, it follows from
\cite[proof of Proposition 2.1]{Rosier+Zhang2010} that the commutator
\[
 [b_j,J]\colon L^2(\mathbb T^3)\longrightarrow L^2(\mathbb T^3;\mathbb R^3)
\]
is bounded. As $J$ commutes with $\Psol$ and spatial derivatives,
\[
 \|(B_jJ-JB_j)v\|_2\le C\|\nabla v\|_2,
\]
where $C=C(j,N)$.
Using $\|B_jv\|_2\le\|b_j\|_\infty\|\nabla v\|_2$, we obtain
\[
 \begin{aligned}
 \tfrac{\mu}{2}\Big|\sum_j(B_jv,(B_jJ-JB_j)v)_2\Big|
 &\le C\|\nabla v\|_2^2
 \le C\|v\|_{H^{1/2}}\|v\|_{H^{3/2}}\\
 &\le \tfrac12\|v\|_{H^{3/2}}^2+C'\|v\|_{H^{1/2}}^2,
 \end{aligned}
\]
where $C=C(\mu,N)$ and $C'=C'(\mu,N)$.
Combining this estimate with the identity $\|\nabla v\|_{H^{1/2}}^2
=\|v\|_{H^{3/2}}^2-\|v\|_{H^{1/2}}^2$, we obtain
\eqref{eq:coercivity} by density.

For $w,z\in H^1_\sigma$, we have the bilinear estimate
\begin{equation}\label{eq:convection-bilinear}
 \|\Psol((w\cdot\nabla)z)\|_{H^{-1/2}}
 \le C\|w\|_6\|\nabla z\|_2
 \le C\|w\|_{H^1}\|z\|_{H^1},
\end{equation}
where we used the boundedness of $\Psol$ on $H^{-1/2}$, H\"older's
inequality and the embeddings $L^{3/2}\hookrightarrow H^{-1/2}$ and
$H^1\hookrightarrow L^6$. Both bounds in \eqref{eq:nonlinear-lipschitz}
follow from \eqref{eq:convection-bilinear}.
Thus \cite[Theorem 3.3]{Agresti+Veraar2024b} gives a unique maximal
variational solution, and Lemma~\ref{lem:solution-equivalence} yields the claim.
\end{proof}

\begin{remark}
The proof of Theorem~\ref{thm:local-solution} is standard, but we are
not aware of a direct reference for local well-posedness with Stratonovich
transport noise in the sense of Definition~\ref{def:local-strong}.
Agresti and Veraar proved local well-posedness in critical Besov spaces
for the Navier--Stokes equations with this type of noise
\cite[Theorem 2.4]{Agresti+Veraar2024a}.
By the embedding $H^{1/2}_\sigma\hookrightarrow B^{1/2}_{2,4}$,
their theorem applies to initial data in $H^{1/2}_\sigma$ and gives
\[
 u\in C([0,\tau);B^{1/2}_{2,4})
       \cap L^4_{\mathrm{loc}}([0,\tau);H^1_\sigma),
 \qquad \mathbb P\text{-a.s.}
\]
These bounds alone do not imply the regularity required by
Definition~\ref{def:local-strong}(iii). In Theorem~\ref{thm:local-solution},
we use a variational argument to establish continuity in $H^{1/2}_\sigma$
and $L^2(0,\tau_m;H^{3/2}_\sigma)$ regularity for every $m\ge1$.
\end{remark}

\subsection{Continuation in the critical spacetime norm}
Agresti and Veraar \cite[Theorem 3.3]{Agresti+Veraar2024b} established
a criterion for finite-time blow-up in terms of the $H^{1/2}$ energy
$E(t)$ defined in the proof of Lemma~\ref{lem:solution-equivalence}.
For the stability argument in Section~\ref{sec:rough-data}, it is
convenient to use the following equivalent criterion for \eqref{eq:ns}
in terms of the critical spacetime norm $\|u\|_{L^5(D_t)}$.

\begin{proposition}[$L^5$ blow-up criterion]\label{prop:serrin}
The solution $(u,\tau_N)$ of Theorem~\ref{thm:local-solution}
belongs to $L^5(D_t)$ for every $0<t<\tau_N$, $\mathbb P$-a.s., and satisfies
\begin{equation}\label{eq:serrin}
 \mathbb{P}\{\tau_N<\infty,\
             \|u\|_{L^5(D_{\tau_N})}<\infty\}=0 .
\end{equation}
\end{proposition}

\begin{proof}
The embedding $H^{9/10}\hookrightarrow L^5$ and Sobolev interpolation give,
for every $0<t<\tau_N$,
\[
 \int_0^t\|u(s)\|_5^5\,ds
 \le C\sup_{0\le s\le t}\|u(s)\|_{H^{1/2}}^3
                \int_0^t\|u(s)\|_{H^{3/2}}^2\,ds <\infty,
 \qquad \mathbb{P}\text{-a.s.}
\]
To apply \cite[Theorem 3.3]{Agresti+Veraar2024b}, we estimate the
$H^{1/2}$ energy in terms of $\|u\|_5$. With $J=(I-\Delta)^{1/2}$,
H\"older's inequality and $H^{3/10}\hookrightarrow L^{5/2}$ give
\[
 |((u\cdot\nabla)u,Ju)_2|
 \le \|u\|_5\|\nabla u\|_{5/2}\|Ju\|_{5/2}
 \le C\|u\|_5\|u\|_{H^{13/10}}^2 .
\]
Sobolev interpolation gives
\[
 \|u\|_{H^{13/10}}
 \le \|u\|_{H^{1/2}}^{1/5}\|u\|_{H^{3/2}}^{4/5}.
\]
Young's inequality with exponents $5/4$ and $5$ now gives
\[
 \begin{aligned}
 |((u\cdot\nabla)u,Ju)_2|
 &\le C\|u\|_{H^{3/2}}^{8/5}\bigl(\|u\|_5\|u\|_{H^{1/2}}^{2/5}\bigr)\\
 &\le \tfrac14\|u\|_{H^{3/2}}^2+C\|u\|_5^5\|u\|_{H^{1/2}}^2 .
 \end{aligned}
\]
Set
\[
 X(t)=\|u(t)\|_{H^{1/2}}^2
      +\tfrac12\int_0^t\|u(s)\|_{H^{3/2}}^2\,ds .
\]
The variational It\^o formula and the coercivity estimate \eqref{eq:coercivity}
give, for $t<\tau_N$,
\[
 dX\le C(1+\|u\|_5^5)X\,dt+dM,
\]
where $C=C(\mu,N)$ and $M$ is a continuous local martingale.

Set
\[
 A(t)=C\int_0^t(1+\|u(s)\|_5^5)\,ds .
\]
The product rule gives
\[
 d(e^{-A}X)\le e^{-A}\,dM .
\]
Stopped at $\tau_m$, the process
\[
 t\mapsto \frac{e^{-A(t)}X(t)}{1+X(0)}
\]
is a nonnegative supermartingale with initial value at most one. Doob's maximal
inequality and $\tau_m\uparrow\tau_N$ then give
\[
 \sup_{t<\tau_N}e^{-A(t)}X(t)<\infty,\qquad \mathbb{P}\text{-a.s.}
\]
On the event in \eqref{eq:serrin}, $A(\tau_N-)<\infty$, so
\[
 \sup_{t<\tau_N}X(t)
 \le e^{A(\tau_N-)}\sup_{t<\tau_N}e^{-A(t)}X(t)<\infty ,
 \qquad \mathbb{P}\text{-a.s.}
\]
By \cite[Theorem 3.3]{Agresti+Veraar2024b}, we obtain
\[
 \sup_{t<\tau_N}X(t)=\infty,\qquad
 \mathbb{P}\text{-a.s. on }\{\tau_N<\infty\}.
\]
This proves \eqref{eq:serrin}.
\end{proof}

\section{Uniform estimate for the stochastic Stokes equation}\label{sec:scale}

\subsection{Stokes solution operators and the critical estimate}\label{subsec:stokes-operators}
Fix $\mu>0$ and $N\ge1$. Using the notation $\mathcal A_N$ introduced
in Section~\ref{sec:local-lifetimes}, we consider the stochastic Stokes
equation on $\mathbb T^3$ with transport noise, initial velocity $w_0$
and forcing tensor $f$,
\begin{equation}\label{eq:stokes-ito}
 dw=\bigl[-\mathcal A_N w+\Psol(\nabla\cdot f)\bigr]\,dt
       +\sqrt{\mu}\sum_j B_jw\,dW_t^j .
\end{equation}

Let $0<T<\infty$ and $w_0\in L^2_\sigma(\mathbb T^3)$. Suppose that
$\|f\|_{L^2(D_T)}<\infty$, $\mathbb P$-a.s. By \cite[Lemma 9.1]{Agresti2026},
equation~\eqref{eq:stokes-ito} admits a unique solution
$w(\cdot\,;w_0,f)\in C([0,T];L^2_\sigma)\cap L^2(0,T;H^1_\sigma)$,
$\mathbb P$-a.s.
We define the stochastic Stokes solution operators by
\begin{equation}\label{eq:stokes-maps}
 S_{\mu,N}w_0:=w(\cdot\,;w_0,0),\qquad
 T_{\mu,N}f:=w(\cdot\,;0,f).
\end{equation}
By linearity and uniqueness,
\[
 w(\cdot\,;w_0,f)=S_{\mu,N}w_0+T_{\mu,N}f .
\]

Fix the noise intensity $\mu>0$ and the exponent $a>0$ in the
Fourier weights~\eqref{eq:fourier-weights}. We prove that $S_{\mu,N}$
and $T_{\mu,N}$ are uniformly bounded in $T$ and $N$.

\begin{theorem}\label{thm:linear}
For every integer $N\ge1$ and $0<T\le\infty$, the operators in
\eqref{eq:stokes-maps} are bounded linear maps
\[
 \begin{aligned}
 S_{\mu,N}&\colon \dot H^{1/2}_\sigma(\mathbb T^3)
     \longrightarrow L^5(\Omega\times D_T),\\
 T_{\mu,N}&\colon L^5_{\mathcal F}(\Omega;L^{5/2}(D_T;\mathbb R^{3\times3}))
     \longrightarrow L^5(\Omega\times D_T).
 \end{aligned}
\]
More precisely,
\begin{equation}\label{eq:linear-endpoints}
 \left\{
 \begin{aligned}
 \|S_{\mu,N}u_0\|_{L^5(\Omega\times D_T)}
 &\le C\|u_0\|_{H^{1/2}},\\
 \|T_{\mu,N}f\|_{L^5(\Omega\times D_T)}
 &\le C\|f\|_{L^5(\Omega;L^{5/2}(D_T))},
 \end{aligned}
 \right.
\end{equation}
where the constant $C=C(\mu,a)$ is independent of $N$ and $T$.
\end{theorem}

\begin{remark}
For $0<T<\infty$, the map
\[
 S_{\mu,N}\colon H^{1/2}_\sigma(\mathbb T^3)
 \longrightarrow L^5(\Omega\times D_T)
\]
is bounded uniformly in $N$, even without the mean-zero assumption.
Indeed, $S_{\mu,N}c=c$ for every constant vector $c\in\mathbb R^3$.
Applying \eqref{eq:linear-endpoints} to $w_0-\widehat w_0(0)$ gives
\[
 \|S_{\mu,N}w_0\|_{L^5(\Omega\times D_T)}
 \le C\|w_0-\widehat w_0(0)\|_{H^{1/2}}
      +T^{1/5}|\widehat w_0(0)|.
\]
For $T=\infty$, the mean-zero assumption is essential, since
$S_{\mu,N}c\notin L^5(\Omega\times D_\infty)$ for every $c\ne0$.
\end{remark}

We defer the proof of Theorem~\ref{thm:linear} to Section~\ref{sec:critical-stokes}.
On $\mathcal Q=(0,2)\times\mathbb T^3$, we first show that
\[
 T_{\mu,N}\colon L^5_{\mathcal F}(\Omega;L^6(\mathcal Q))
 \longrightarrow L^5(\Omega;L^6(\mathcal Q))
\]
is a bounded linear map with operator norm at most $C=C(\mu,a)$, uniformly in $N$.
In fact, we prove a sharper multiplicative estimate in
Corollary~\ref{cor:forcing-five-six}. Interpolating this estimate with
the energy bound yields the critical $L^5$ estimate for $T_{\mu,N}$ on $\mathcal Q$.

\subsection{The periodic estimate and its rescaling}
Fix $R\ge1$ and $0<T<\infty$. Write
\[
 \mathbb T_R^3=\mathbb R^3/(R\mathbb Z^3),\qquad
 \mathcal Q_{T,R}=(0,T)\times\mathbb T_R^3,\qquad
 \mathcal Q_{2,1}=\mathcal Q.
\]
Recall the transport fields $b_j$ defined in \eqref{eq:real-transport-fields}.
For each $j$, define the rescaled field $b_j^R\colon\mathbb T_R^3\to\mathbb R^3$ by
\[
 b_j^R(y)=b_j(y/R).
\]
On $\mathbb T_R^3$, we consider the corresponding stochastic Stokes equation
\begin{equation}\label{eq:periodic-stokes}
 dv^R=\big[\Delta v^R+\Psol(\nabla\cdot f)\big]\,ds
    +\sqrt{\mu}\sum_j\Psol\big((b_j^R\cdot\nabla)v^R\big)\circ d\beta_s^j,
    \qquad \nabla\cdot v^R=0,\quad v^R(0)=0,
\end{equation}
where $\Psol$ is the Leray projection on $\mathbb T_R^3$ and
$(\beta^j)_j$ are independent standard Brownian motions.
For simplicity, when $R$ is fixed, we write $v$ for $v^R$ and set
\[
 B_j^R v=\Psol\bigl((b_j^R\cdot\nabla)v\bigr).
\]

\begin{definition}[Energy solution]\label{def:periodic-energy}
Suppose that $f\in L^2(\mathcal Q_{T,R};\mathbb R^{3\times3})$, $\mathbb P$-a.s.
We say that $v^R$ is an energy solution of
\eqref{eq:periodic-stokes} on $[0,T]$ if
\[
 v^R\in C([0,T];L^2_\sigma(\mathbb T_R^3))
       \cap L^2(0,T;H^1_\sigma(\mathbb T_R^3)),\qquad \mathbb P\text{-a.s.},
\]
and, for every smooth divergence-free test field
$\varphi\colon\mathbb T_R^3\to\mathbb R^3$,
the following identity holds $\mathbb P$-a.s.\ for all $s\in[0,T]$.
\[
 \begin{aligned}
 (v^R(s),\varphi)_2
 &=-\int_0^s\!\left[(\nabla v^R,\nabla\varphi)_2+(f,\nabla\varphi)_2
       +\tfrac{\mu}{2}\sum_j(B_j^Rv^R,B_j^R\varphi)_2\right]dt\\
 &\quad+\sqrt{\mu}\sum_j\int_0^s(B_j^Rv^R,\varphi)_2\,d\beta_t^j .
 \end{aligned}
\]
\end{definition}

Since each $B_j^R$ remains skew-symmetric in $L^2_\sigma(\mathbb T_R^3)$,
standard variational theory gives a unique energy solution and the
following energy estimate (see \cite[Lemma 9.1]{Agresti2026} for $R=1$).

\begin{lemma}\label{lem:global-energy-stokes}
Suppose that
\[
 f\in L^2_{\mathrm{loc}}\bigl([0,\infty)\times\mathbb T_R^3\bigr),
 \qquad \mathbb P\text{-a.s.}
\]
Then \eqref{eq:periodic-stokes} admits a unique global energy solution
\[
 v^R\in C_{\mathrm{loc}}\bigl([0,\infty);L^2_\sigma(\mathbb T_R^3)\bigr)
       \cap L^2_{\mathrm{loc}}\bigl([0,\infty);H^1_\sigma(\mathbb T_R^3)\bigr),
 \qquad \mathbb P\text{-a.s.}
\]
Moreover, for every $T>0$,
\begin{equation}\label{eq:global-energy-stokes}
 \sup_{0\le s\le T}\|v^R(s)\|_2
       +\|\nabla v^R\|_{L^2(\mathcal Q_{T,R})}
 \le C\|f\|_{L^2(\mathcal Q_{T,R})},
 \qquad \mathbb P\text{-a.s.},
\end{equation}
where the constant $C=C(\mu,a)$ is independent of $R$, $N$ and $T$.
\end{lemma}

The $L^6$ estimate below is proved at the end of this section.

\begin{lemma}\label{lem:periodic-six}
For $f\in L^6(\Omega;L^2(\mathcal{Q}_{T,R}))\cap L^6(\Omega\times \mathcal{Q}_{T,R})$,
the energy solution $v$ of \eqref{eq:periodic-stokes} satisfies
\begin{equation}\label{eq:rescaled-six}
 \|v\|_{L^6(\Omega\times \mathcal{Q}_{T,R})}
 \le C\bigl(\|f\|_{L^6(\Omega;L^2(\mathcal{Q}_{T,R}))}
                  +\|f\|_{L^6(\Omega\times \mathcal{Q}_{T,R})}\bigr),
\end{equation}
where the constant $C=C(\mu,a)$ is independent of $R$, $N$ and $T$.
\end{lemma}

Let $v=T_{\mu,N}f$ on $\mathcal Q$ and let $(W^j)_j$ be the Brownian
motions driving $v$. For $R\ge1$, set
\[
 v^R(s,y)=v(s/R^2,y/R),\qquad f_R(s,y)=R^{-1}f(s/R^2,y/R),\qquad
 \beta_s^j=R W^j_{s/R^2}.
\]
Then $v^R$ solves \eqref{eq:periodic-stokes} on
$\mathcal Q_{2R^2,R}$ with forcing $f_R$. The change of variables
$(t,x)=(s/R^2,y/R)$ gives
\[
 \begin{cases}
 \|v^R\|_{L^6(\Omega\times\mathcal Q_{2R^2,R})}
    =R^{5/6}\|v\|_{L^6(\Omega\times\mathcal Q)},\\
 \|f_R\|_{L^6(\Omega;L^2(\mathcal Q_{2R^2,R}))}
    =R^{3/2}\|f\|_{L^6(\Omega;L^2(\mathcal Q))},\\
 \|f_R\|_{L^6(\Omega\times\mathcal Q_{2R^2,R})}
    =R^{-1/6}\|f\|_{L^6(\Omega\times\mathcal Q)}.
 \end{cases}
\]
Applying Lemma~\ref{lem:periodic-six} to $v^R$ yields the following
corollary for the Stokes equation on $\mathcal Q$.

\begin{corollary}\label{cor:scale-six}
If $f\in L^6(\Omega;L^2(\mathcal Q))\cap L^6(\Omega\times\mathcal Q)$,
then $v=T_{\mu,N}f$ satisfies, for every $R\ge1$,
\begin{equation}\label{eq:scale-six}
 \|v\|_{L^6(\Omega\times\mathcal Q)}
 \le C\left(
 R^{2/3}\|f\|_{L^6(\Omega;L^2(\mathcal Q))}
 +R^{-1}\|f\|_{L^6(\Omega\times\mathcal Q)}
 \right),
\end{equation}
where the constant $C=C(\mu,a)$ is independent of $R$ and $N$.
\end{corollary}

We use Lenglart's inequality (see \cite[Section 1, Corollary II]{Lenglart1977}
for details) to lower the integrability exponent in
$\omega$, keeping $R$ fixed in \eqref{eq:scale-six} for all stopped
forcings $\mathbf1_{(0,\tau]}f$. We then choose $R$ to balance the two
forcing terms.

\begin{lemma}[Lenglart's domination inequality]\label{lem:lenglart}
Let $A,B$ be continuous increasing processes on $[0,T]$ with
$A_0=B_0=0$ and $\mathbb E B_T<\infty$. If
$\mathbb E A_\tau\le\mathbb E B_\tau$ for every stopping time $\tau\le T$, then
\[
 \mathbb E A_T^\alpha\le C\,\mathbb E B_T^\alpha,
 \qquad 0<\alpha<1,
\]
where the constant $C=C(\alpha)$ is independent of $T$.
\end{lemma}

\begin{corollary}\label{cor:forcing-five-six}
For every $f\in L^5_\omega L^6_{t,x}(\mathcal Q)$,
\[
 \|T_{\mu,N}f\|_{L^5_\omega L^6_{t,x}(\mathcal Q)}
 \le C
 \|f\|_{L^5_\omega L^2_{t,x}(\mathcal Q)}^{3/5}
 \|f\|_{L^5_\omega L^6_{t,x}(\mathcal Q)}^{2/5},
\]
where the constant $C=C(\mu,a)$ is independent of $N$.
\end{corollary}
\begin{proof}
First suppose that $f$ is bounded and fix $R\ge1$.
For a sufficiently large constant $C'=C'(\mu,a)$, define
\[
 A_t=\int_{D_t}|T_{\mu,N}f|^6,
 \qquad
 B_t=C'\left[
 R^4\left(\int_{D_t}|f|^2\right)^3+R^{-6}\int_{D_t}|f|^6\right].
\]
For every stopping time $\tau\le2$, uniqueness of energy solutions gives
$T_{\mu,N}f=T_{\mu,N}(\mathbf1_{(0,\tau]}f)$ up to $\tau$. Applying
Corollary~\ref{cor:scale-six} to the stopped forcing gives
\[
 \mathbb E A_\tau
 \le \mathbb E\int_{\mathcal Q}|T_{\mu,N}(\mathbf1_{(0,\tau]}f)|^6
 \le \mathbb E B_\tau .
\]
Lemma~\ref{lem:lenglart} with $\alpha=5/6$ gives
\[
 \|T_{\mu,N}f\|_{L^5_\omega L^6_{t,x}(\mathcal Q)}
 \le C\left(
 R^{2/3}\|f\|_{L^5_\omega L^2_{t,x}(\mathcal Q)}
 +R^{-1}\|f\|_{L^5_\omega L^6_{t,x}(\mathcal Q)}
 \right).
\]
For $f\ne0$, choose
\[
 R=\left(
 |\mathcal Q|^{1/3}
 \frac{\|f\|_{L^5_\omega L^6_{t,x}(\mathcal Q)}}
      {\|f\|_{L^5_\omega L^2_{t,x}(\mathcal Q)}}
 \right)^{3/5}\ge1.
\]
This proves the estimate for bounded $f$. The general case follows by density.
\end{proof}

\subsection{Local estimates on a fixed cylinder}
To prove Lemma~\ref{lem:periodic-six}, we first establish a pointwise
estimate for $v$ that is uniform in $R$ and $N$.
On a backward cylinder
\[
 Q=I\times B=(t_0-\varrho^2,t_0)\times B(x_0,\varrho),\qquad \varrho>0,
\]
we define local weak solutions as in \cite[Definition 5.1]{Agresti2026}.
We introduce the drift pressure $\pi$ and the noise pressures
$\widetilde\pi_j$ so that we can test the equation against any
$\varphi\in C_c^\infty(B;\mathbb R^3)$.

\begin{definition}[Local weak solution on $Q$]\label{def:local-weak-stokes}
Suppose that $f\in L^2(Q)$, $\mathbb P$-a.s.
We say that $(v,\pi,(\widetilde\pi_j)_j)$ is a local weak solution to
\eqref{eq:periodic-stokes} on $Q$ if the following conditions are satisfied.
\begin{enumerate}
\item[(1)] The processes
\[
 v:I\times\Omega\to H^1(B;\mathbb R^3),\quad
 \pi:I\times\Omega\to L^2(B),\quad
 \widetilde\pi:I\times\Omega\to H^1(B;\ell^2)
\]
satisfy, $\mathbb P$-a.s.,
\[
 \begin{aligned}
 v&\in C(\overline I;L^2(B;\mathbb R^3))\cap L^2(I;H^1(B;\mathbb R^3)),\\
 \pi&\in L^2(Q),\qquad \widetilde\pi=(\widetilde\pi_j)_j\in L^2(I;H^1(B;\ell^2)).
 \end{aligned}
\]
\item[(2)] $\mathbb P$-a.s., for every $t\in\overline I$ and every
$\varphi\in C_c^\infty(B;\mathbb R^3)$,
\[
 \begin{aligned}
 \int_B v(t)\cdot\varphi\,dy
 &=\int_B v(t_0-\varrho^2)\cdot\varphi\,dy
   +\int_{t_0-\varrho^2}^t\!\!\int_B \pi\,\nabla\cdot\varphi\,dy\,ds\\
 &\quad-\int_{t_0-\varrho^2}^t\!\!\int_B
   \Big((1+\mu)\nabla v+f-\tfrac{\mu}{2}\sum_j\nabla\widetilde\pi_j\otimes b_j^R\Big)
   :\nabla\varphi\,dy\,ds\\
 &\quad+\sqrt{\mu}\sum_j\int_{t_0-\varrho^2}^t
   \Big(\int_B\big((b_j^R\cdot\nabla)v-\nabla\widetilde\pi_j\big)
   \cdot\varphi\,dy\Big)\,d\beta_s^j .
 \end{aligned}
\]
For almost every $(s,\omega)\in I\times\Omega$, the following identities
hold in $\mathscr D'(B)$.
\begin{equation}\label{eq:local-pressure-equations}
 \left\{\begin{aligned}
 &\nabla\cdot v = 0,\\
 &\Delta\pi = \nabla^2:\Big(f-\tfrac{\mu}{2}\sum_j\nabla\widetilde\pi_j\otimes b_j^R\Big),\\
 &\Delta\widetilde\pi_j = \nabla\cdot\big((b_j^R\cdot\nabla)v\big)
   \quad\text{for each }j .
 \end{aligned}\right.
\end{equation}
\end{enumerate}
\end{definition}

For $0<r\le1$, let $Q_r=I_r\times B_r$ be the cylinder at relative scale $r$, where
\[
 I_r=(-r^2/4,0)\quad\text{and}\quad B_r=B(0,r/2).
\]

For a local weak solution on $Q_r$ with $f\in L^6(\Omega\times Q_r)$,
we measure the spatial oscillations of the velocity and pressures by
$\mathcal L_{Q_r}$ and include the forcing in $\mathcal L^\#_{Q_r}$.
Using the averaged norms of Section~\ref{subsec:notation}, we set
\begin{align*}
 \mathcal{L}_{Q_r}(v,\pi,\widetilde\pi)=\max\big\{&
 \big\|\|v-\langle v\rangle_{B_r}\|_{\underline L^2(Q_r)}\big\|_{L_\omega^6},\quad
 \big\|\|\pi-\langle\pi\rangle_{B_r}\|_{\underline L^2(I_r;\underline H^{-1}(B_r))}\big\|_{L_\omega^6},\\
 &\tfrac{1}{\sqrt{3}}\big\|\|\widetilde\pi-\langle\widetilde\pi\rangle_{B_r}\|_{\underline L^3(I_r;\underline L^2(B_r;\ell^2))}
                        \big\|_{L_\omega^6}\big\},\\
 \mathcal{L}^\#_{Q_r}(v,\pi,\widetilde\pi,f)=\max\big\{&\mathcal{L}_{Q_r}(v,\pi,\widetilde\pi),\quad
             \big\|\|f\|_{\underline L^6(Q_r)}\big\|_{L_\omega^6}\big\}.
\end{align*}

Agresti's stochastic Caccioppoli inequality \cite[Theorem 5.2]{Agresti2026}
controls the velocity oscillation uniformly in time on $Q_\eta$.
His local smoothing estimate \cite[Theorem 6.1]{Agresti2026} gives
spatial regularity with a constant depending on the derivatives of
the transport fields.

\begin{lemma}\label{lem:shell-caccioppoli}
Let $(v,\pi,\widetilde\pi)$ be a local weak solution of
\eqref{eq:periodic-stokes} on $Q_1$ with $f\in L^6(\Omega\times Q_1)$.
For every $0<\eta<1$,
\begin{equation}\label{eq:shell-caccioppoli}
 \Big\|\sup_{t\in I_\eta}
       \|v(t)-\langle v\rangle_{B_\eta}(t)\|_{\underline L^2(B_\eta)}\Big\|_{L_\omega^6}
 \le C\mathcal{L}^\#_{Q_1}(v,\pi,\widetilde\pi,f),
\end{equation}
where the constant $C=C(\mu,\eta)$ is independent of $R$ and $N$.
Moreover, if $\|(b_j^R)_j\|_{W^{1,\infty}(B_1;\ell^2)}\le K$, then
\begin{equation}\label{eq:shell-local-smoothing}
 \Big\|\sup_{t\in I_{1/2}}\|v(t)\|_{B^{2/3}_{6,6}(B_{1/2})}\Big\|_{L_\omega^6}
 \le C\left(
    \big\|\|v\|_{\underline L^2(Q_1)}\big\|_{L_\omega^6}+\mathcal{L}^\#_{Q_1}(v,\pi,\widetilde\pi,f)\right),
\end{equation}
where the constant $C=C(\mu,K)$ is independent of $R$ and $N$.
\end{lemma}

\begin{corollary}\label{cor:shell-point-value}
Under the assumptions of Lemma~\ref{lem:shell-caccioppoli} with
$\|(b_j^R)_j\|_{W^{1,\infty}(B_1;\ell^2)}\le K$,
\[
 \big(\mathbb E|v(0,0)|^6\big)^{1/6}
 \le C\left(\big\|\|v\|_{\underline L^2(Q_1)}\big\|_{L_\omega^6}
           +\mathcal{L}^\#_{Q_1}(v,\pi,\widetilde\pi,f)\right),
\]
where the constant $C=C(\mu,K)$ is independent of $R$ and $N$.
\end{corollary}
\begin{proof}
Let $s_n\uparrow0$ in $I_{1/2}$. On paths for which
\[
 \sup_{s\in I_{1/2}}\|v(s,\omega)\|_{B^{2/3}_{6,6}(B_{1/2})}<\infty,
\]
a subsequence of $v(s_n)$ converges weakly in $B^{2/3}_{6,6}(B_{1/2})$.
Its limit is $v(0)$ by $L^2$ continuity. Weak lower semicontinuity gives
\[
 \|v(0)\|_{B^{2/3}_{6,6}(B_{1/2})}
 \le \sup_{s\in I_{1/2}}\|v(s)\|_{B^{2/3}_{6,6}(B_{1/2})}.
\]
The result follows from $B^{2/3}_{6,6}(B_{1/2})\hookrightarrow
C^0(\overline{B_{1/2}})$ and \eqref{eq:shell-local-smoothing}.
\end{proof}

At high frequencies we use Agresti's one-step improvement
\cite[Lemma 8.3]{Agresti2026}, which is uniform in $N/R$.

\begin{lemma}\label{lem:shell-oscillation}
For every $0<\gamma<1/6$ there exist $0<\eta\le1/4$ and $L_0\ge1$,
independent of $R$ and $N$, such that whenever $N/R\ge L_0$, every
local weak solution of \eqref{eq:periodic-stokes} on $Q_1$ with
$f\in L^6(\Omega\times Q_1)$ satisfies
\begin{equation}\label{eq:shell-oscillation}
 \mathcal{L}_{Q_\eta}(v,\pi,\widetilde\pi)\le\eta^\gamma \mathcal{L}^\#_{Q_1}(v,\pi,\widetilde\pi,f).
\end{equation}
\end{lemma}

We follow the iteration in \cite[proofs of Theorems 8.2 and 9.4]{Agresti2026}.
Rescaling $Q_r$ to $Q_1$ changes the period to $R/r$ and the frequency
to $rN/R$. We iterate \eqref{eq:shell-oscillation} until $rN/R\le L_0$,
when the derivatives of the rescaled fields are uniformly bounded.

For $z=(t,x)\in\mathcal{Q}_{T,R}$, set $Q(z)=I(z)\times B(z)$ with
\[
 I(z)=(t-1/4,t)\quad\text{and}\quad B(z)=x+B_1.
\]
For $t<1/4$, the cylinder $Q(z)$ extends to negative times.
Since the energy solution of \eqref{eq:periodic-stokes} satisfies $v(0)=0$,
we extend $v$, $f$ and both pressures by zero to negative times and use
independent Brownian increments there.

\begin{lemma}\label{lem:cylinder-point}
Fix $z=(t,x)\in\mathcal{Q}_{T,R}$. Let $(v,\pi,\widetilde\pi)$ be
a local weak solution of \eqref{eq:periodic-stokes} on $Q(z)$ with
$f\in L^6(\Omega\times Q(z))$. Then
\begin{equation}\label{eq:local-six}
 \big(\mathbb E|v(t,x)|^6\big)^{1/6}
 \le C\left(
   \Big\|\sup_{s\in I(z)}\|v(s)\|_{\underline L^2(B(z))}\Big\|_{L_\omega^6}
     +\mathcal{L}^\#_{Q(z)}(v,\pi,\widetilde\pi,f)\right),
\end{equation}
where the constant $C=C(\mu,a)$ is independent of $z$, $R$ and $N$.
\end{lemma}
\begin{proof}
We first work at the origin. For $0<r\le1$, differentiating
$b_j^{R/r}(y)=b_j(ry/R)$ in \eqref{eq:real-transport-fields} gives
\[
 \begin{aligned}
 \nabla_y b_{k,\alpha,\cos}^{R/r}(y)
 &=-\tfrac{2\pi r}{R}\,b_{k,\alpha,\sin}^{R/r}(y)\otimes k,\\
 \nabla_y b_{k,\alpha,\sin}^{R/r}(y)
 &=\tfrac{2\pi r}{R}\,b_{k,\alpha,\cos}^{R/r}(y)\otimes k .
 \end{aligned}
\]
By \eqref{eq:fourier-weights},
\[
 \|(b_j^{R/r})_j\|_{W^{1,\infty}(B_1;\ell^2)}
 \le C\left(\sum_{k\in K_N}|\theta_k^N|^2
       \big(1+(2\pi r|k|/R)^2\big)\right)^{1/2}
 \le C(1+rN/R),
\]
where $N\le |k|\le2N$ for $k\in K_N$.

For $0<r\le1$, set
\[
 (v_r,\pi_r,\widetilde\pi_r,f_r)(s,y)
 =(v,r\pi,\widetilde\pi,rf)(r^2s,ry),\qquad (s,y)\in Q_1.
\]
Fix $\gamma=1/12$ and take $\eta,L_0$ from Lemma~\ref{lem:shell-oscillation}.
If $N/R\le L_0$, apply Corollary~\ref{cor:shell-point-value}
with $K=C(1+L_0)$. Since
\[
 \|v\|_{\underline L^2(Q_1)}
 \le \sup_{s\in I_1}\|v(s)\|_{\underline L^2(B_1)},
\]
the corollary gives \eqref{eq:local-six} at the origin.

Suppose $N/R>L_0$. Set $r_j=\eta^j$ and choose $m\ge1$ so that
\[
 r_m N/R\le L_0<r_{m-1}N/R .
\]
At scale $r_m$ the same choice $K=C(1+L_0)$ is admissible.
We need bounds on $v_{r_m}$ and its pressures that do not grow with $m$.

On $Q_1$ the rescaled fields satisfy
\[
 \begin{aligned}
 dv_r
 &=\Big[(1+\mu)\Delta v_r-\nabla\pi_r
     +\nabla\cdot\Big(f_r-\tfrac{\mu}{2}\sum_j
       \nabla\widetilde\pi_{r,j}\otimes b_j^{R/r}\Big)\Big]\,ds\\
 &\quad+\sqrt{\mu}\sum_j\big((b_j^{R/r}\cdot\nabla)v_r
       -\nabla\widetilde\pi_{r,j}\big)\,d\beta_r^j(s),
 \qquad \nabla\cdot v_r=0,
 \end{aligned}
\]
with $b_j^{R/r}(y)=b_j^R(ry)$ and
$\beta_r^j(s)=r^{-1}(\beta^j_{r^2s}-\beta^j_{-r^2/4})$ on $I_1$.
Since $|Q_r|=r^5|Q_1|$,
\begin{equation}\label{eq:rescaled-forcing-bound}
 \big\|\|f_r\|_{\underline L^6(Q_1)}\big\|_{L_\omega^6}
 = r\big\|\|f\|_{\underline L^6(Q_r)}\big\|_{L_\omega^6}
 \le r^{1/6}\big\|\|f\|_{\underline L^6(Q_1)}\big\|_{L_\omega^6}
 \le r^{1/6}\mathcal{L}^\#_{Q_1}(v,\pi,\widetilde\pi,f).
\end{equation}
For $j<m$, the rescaled transport fields have period $R/r_j$ and
$r_jN/R>L_0$. To apply \eqref{eq:shell-oscillation}, note that
the factor $r_j$ in $\pi_{r_j}$ compensates for the scaling of the
gradient in the dual norm $\underline H^{-1}$. Thus the change of
variables $(s,y)\mapsto(r_j^2s,r_jy)$ gives
\[
 \mathcal{L}_{Q_\eta}(v_{r_j},\pi_{r_j},\widetilde\pi_{r_j})
 =\mathcal{L}_{Q_{r_{j+1}}}(v,\pi,\widetilde\pi)
 \quad\text{and}\quad
 \mathcal{L}_{Q_1}(v_{r_j},\pi_{r_j},\widetilde\pi_{r_j})
 =\mathcal{L}_{Q_{r_j}}(v,\pi,\widetilde\pi).
\]
By \eqref{eq:shell-oscillation} and \eqref{eq:rescaled-forcing-bound},
\[
 \mathcal{L}_{Q_{r_{j+1}}}(v,\pi,\widetilde\pi)
 \le\eta^\gamma\max\big\{\mathcal{L}_{Q_{r_j}}(v,\pi,\widetilde\pi),\,r_j^{1/6}\mathcal{L}^\#_{Q_1}(v,\pi,\widetilde\pi,f)\big\}.
\]
Since $r_j^{1/6}\le r_j^\gamma$, induction and \eqref{eq:rescaled-forcing-bound} give
\begin{equation}\label{eq:rescaled-oscillation-forcing}
 \mathcal{L}^\#_{Q_1}(v_{r_j},\pi_{r_j},\widetilde\pi_{r_j},f_{r_j})
 \le r_j^\gamma\mathcal{L}^\#_{Q_1}(v,\pi,\widetilde\pi,f),
 \qquad 0\le j\le m.
\end{equation}
In particular,
\begin{equation}\label{eq:velocity-oscillation-scales}
 \Big\|\|v-\langle v\rangle_{B_{r_m}}\|_{\underline L^2(Q_{r_m})}\Big\|_{L_\omega^6}
 \le r_m^\gamma\mathcal{L}^\#_{Q_1}(v,\pi,\widetilde\pi,f).
\end{equation}

Corollary~\ref{cor:shell-point-value} requires the full velocity
on $Q_{r_m}$, so it remains to bound its spatial mean.
For $t\in I_{r_m}$, write
\[
 \langle v\rangle_{B_{r_m}}(t)
 =\langle v\rangle_{B_{r_1}}(t)
 +\sum_{j=1}^{m-1}\bigl(\langle v\rangle_{B_{r_{j+1}}}(t)
                        -\langle v\rangle_{B_{r_j}}(t)\bigr).
\]
Since $|B_{r_1}|=\eta^3|B_1|$, Cauchy--Schwarz gives
\[
 \Big\|\sup_{I_{r_1}}|\langle v\rangle_{B_{r_1}}|\Big\|_{L_\omega^6}
 \le \eta^{-3/2}\Big\|\sup_{t\in I_1}\|v(t)\|_{\underline L^2(B_1)}\Big\|_{L_\omega^6}.
\]
For $1\le j<m$ and $t\in I_{r_{j+1}}$, the change in the mean is
\[
 \langle v\rangle_{B_{r_{j+1}}}(t)-\langle v\rangle_{B_{r_j}}(t)
 =\fint_{B_{r_{j+1}}}\big(v(t,y)-\langle v\rangle_{B_{r_j}}(t)\big)\,dy .
\]
Since $|B_{r_{j+1}}|=\eta^3|B_{r_j}|$, Cauchy--Schwarz and
\eqref{eq:shell-caccioppoli} applied to $v_{r_{j-1}}$ give, by
\eqref{eq:rescaled-oscillation-forcing},
\begin{equation}\label{eq:successive-means}
 \begin{aligned}
 \Big\|\sup_{I_{r_{j+1}}}|\langle v\rangle_{B_{r_{j+1}}}-\langle v\rangle_{B_{r_j}}|\Big\|_{L_\omega^6}
 &\le \eta^{-3/2}\Big\|\sup_{I_{r_j}}\|v-\langle v\rangle_{B_{r_j}}\|_{\underline L^2(B_{r_j})}\Big\|_{L_\omega^6}\\
 &\le C r_{j-1}^{\gamma}\mathcal{L}^\#_{Q_1}(v,\pi,\widetilde\pi,f),
 \end{aligned}
\end{equation}
where the constant $C=C(\mu,\eta)$ is independent of $j$, $R$ and $N$.
Since $\sum_{j=1}^{m-1}r_{j-1}^\gamma\le(1-\eta^\gamma)^{-1}$,
summing \eqref{eq:successive-means} on $I_{r_m}$ bounds the mean
independently of $m$. Together with \eqref{eq:velocity-oscillation-scales}
this gives
\[
 \big\|\|v_{r_m}\|_{\underline L^2(Q_1)}\big\|_{L_\omega^6}
 \le C\left(
   \Big\|\sup_{t\in I_1}\|v(t)\|_{\underline L^2(B_1)}\Big\|_{L_\omega^6}
   +\mathcal{L}^\#_{Q_1}(v,\pi,\widetilde\pi,f)\right).
\]
As in the case $N/R\le L_0$, Corollary~\ref{cor:shell-point-value} now gives
\eqref{eq:local-six} at the origin, since $v_{r_m}(0,0)=v(0,0)$.

We now prove \eqref{eq:local-six} at an arbitrary point
$z=(t,x)\in\mathcal Q_{T,R}$. Since $Q(z)=z+Q_1$, set
\[
 h_z(s,y)=h(t+s,x+y)\quad (h=v,\pi,\widetilde\pi,f),\qquad
 \beta_z^j(s)=\beta^j_{t+s}-\beta^j_{t-1/4}.
\]
The translated equation on $Q_1$ has transport fields $b_j^R(x+y)$.
For each $k\in K_N^+$ and $\alpha\in\{1,2\}$, write
$j_c=(k,\alpha,\cos)$, $j_s=(k,\alpha,\sin)$ and $\varphi_k=2\pi k\cdot x/R$.
By \eqref{eq:real-transport-fields},
\[
 \left\{\begin{aligned}
 b_{j_c}^R(x+y)&=\cos\varphi_k\,b_{j_c}^R(y)-\sin\varphi_k\,b_{j_s}^R(y),\\
 b_{j_s}^R(x+y)&=\sin\varphi_k\,b_{j_c}^R(y)+\cos\varphi_k\,b_{j_s}^R(y).
 \end{aligned}\right.
\]
To write the equation for $v_z$ in terms of $b_j^R(y)$, set
\[
 \begin{aligned}
 \widehat\beta^{j_c}
 &=\cos\varphi_k\,\beta_z^{j_c}+\sin\varphi_k\,\beta_z^{j_s},
 &\widehat\beta^{j_s}
 &=-\sin\varphi_k\,\beta_z^{j_c}+\cos\varphi_k\,\beta_z^{j_s},\\
 \widehat\pi_{j_c}
 &=\cos\varphi_k\,\widetilde\pi_{z,j_c}+\sin\varphi_k\,\widetilde\pi_{z,j_s},
 &\widehat\pi_{j_s}
 &=-\sin\varphi_k\,\widetilde\pi_{z,j_c}+\cos\varphi_k\,\widetilde\pi_{z,j_s}.
 \end{aligned}
\]
The processes $\widehat\beta^j$ remain independent Brownian motions,
and the $\ell^2$ norm of the noise pressure oscillations
is unchanged. Thus $(v_z,\pi_z,\widehat\pi)$ satisfies
Definition~\ref{def:local-weak-stokes} on $Q_1$ with forcing $f_z$.
Applying the estimate at the origin to $v_z$ gives \eqref{eq:local-six},
since $v_z(0,0)=v(t,x)$.
\end{proof}

\subsection{Velocity and pressure estimates}
We estimate the pressure terms in \eqref{eq:local-six} on the whole
cylinder $\mathcal Q_{T,R}$. All spacetime norms below are taken on
this cylinder.

\begin{lemma}\label{lem:box-velocity-pressure}
Let $v$ be the energy solution of \eqref{eq:periodic-stokes} and let
$\pi,\widetilde\pi_j$ solve \eqref{eq:local-pressure-equations} on
$\mathbb T_R^3$ with spatial mean zero,
\[
 \int_{\mathbb T_R^3}\pi(s,y)\,dy
 =\int_{\mathbb T_R^3}\widetilde\pi_j(s,y)\,dy=0
 \qquad\text{for every }j\text{ and a.e. }s\in(0,T).
\]
Then
\begin{equation}\label{eq:box-velocity-pressure}
 \left\{\begin{array}{@{}l@{}}
 \|v\|_{10/3}+\|\widetilde\pi\|_{L^{10/3}(\ell^2)}\le C\|f\|_2,\\
 \|\nabla\widetilde\pi\|_{L^2(\ell^2)}+\|\pi\|_2\le C'\|f\|_2
 \end{array}\right.
 \qquad \mathbb P\text{-a.s.},
\end{equation}
where the constants $C$ and $C'=C'(\mu)$ are independent of $R$, $N$ and $T$.
\end{lemma}
\begin{proof}
First take $R=1$, so $b_j^R=b_j$. Interpolation and the mean-zero Sobolev inequality give
\[
 \|v\|_{10/3}
 \le C\big(\sup_s\|v(s)\|_2\big)^{2/5}\|\nabla v\|_2^{3/5}
 \le C\|f\|_2
\]
by Lemma~\ref{lem:global-energy-stokes}, whose energy bound holds with
a constant independent of $\mu$ and $a$.

Since $\nabla\cdot b_j=0$, the noise pressure equation in \eqref{eq:local-pressure-equations} gives
\[
 \widetilde\pi_j=\Delta^{-1}\big(\nabla^2:(v\otimes b_j)\big).
\]
For almost every time, the periodic double Riesz transform estimate gives
\[
 \|\widetilde\pi\|_{L^{10/3}_y(\ell^2)}
 \le C\|(v\otimes b_j)_j\|_{L^{10/3}_y(\ell^2)}
 = C\sqrt{6}\,\|v\|_{L^{10/3}_y},
\]
where $\sum_j|b_j|^2=6$. Thus
$\|\widetilde\pi\|_{L^{10/3}(\ell^2)}\le C\|v\|_{10/3}$.

Since $\nabla\widetilde\pi_j=(I-\Psol)((b_j\cdot\nabla)v)$ and
$\sum_j b_j\otimes b_j=2I$, orthogonal projection gives
\begin{equation}\label{eq:noise-pressure-gradient}
 \|\nabla\widetilde\pi\|_{L^2(\ell^2)}^2
 \le \sum_j\|(b_j\cdot\nabla)v\|_2^2
 =2\|\nabla v\|_2^2 .
\end{equation}
For any $L^2$ tensor $h$ on $\mathbb T^3$, Parseval's identity gives
\begin{equation}\label{eq:periodic-pressure-multiplier}
 \|\Delta^{-1}(\nabla^2:h)\|_2\le\|h\|_2 .
\end{equation}
Applying \eqref{eq:periodic-pressure-multiplier} to the drift pressure
in \eqref{eq:local-pressure-equations} and using Cauchy--Schwarz in $j$, we get
\[
 \begin{aligned}
 \|\pi\|_2
 &\le \|f\|_2+\tfrac{\mu}{2}\,\|\textstyle\sum_j\nabla\widetilde\pi_j\otimes b_j\|_2\\
 &\le \|f\|_2+\tfrac{\mu\sqrt{6}}{2}\,\|\nabla\widetilde\pi\|_{L^2(\ell^2)}
 \le C'\|f\|_2,
 \end{aligned}
\]
where the last inequality uses \eqref{eq:noise-pressure-gradient} and
Lemma~\ref{lem:global-energy-stokes}.

For general $R\ge1$, apply the unit-torus estimates on $(0,T/R^2)$ to
the rescaled velocity, pressures and forcing
\[
 (v,R\pi,\widetilde\pi,Rf)(R^2t,Rx).
\]
Each norm in \eqref{eq:box-velocity-pressure} acquires the same factor
$R^{-3/2}$, so the constants are unchanged.
\end{proof}

\subsection{Covering boxes and summation of the local estimates}
To integrate \eqref{eq:local-six}, we group points $z$ whose cylinders
$Q(z)$ lie in a common enlargement. Set $h=R/\lceil8R\rceil$ and let
$i=(n,k)$ range over
$\mathcal I=\{0,\ldots,\lceil8T\rceil-1\}\times\{0,\ldots,\lceil8R\rceil-1\}^3$.
We partition $(0,T]\times\mathbb T_R^3$ into the boxes
$\{Q^{(i)}=I^{(i)}\times B^{(i)}\}_{i\in\mathcal I}$, where
\[
 I^{(i)}=\bigl(\tfrac n8,\min\{\tfrac{n+1}{8},T\}\bigr]
 \quad\text{and}\quad B^{(i)}=\prod_{\ell=1}^3[k_\ell h,(k_\ell+1)h).
\]
Write $I^{(i)}=(s_i,t_i]$ and denote the center of $B^{(i)}$ by
$x_i=h\bigl(k+(\tfrac12,\tfrac12,\tfrac12)\bigr)$.

Fix $z=(s,y)\in Q^{(i)}$. Its backward cylinder
$Q(z)=(s-1/4,s)\times B(y,1/2)$ lies in the common enlargement
\[
 \widehat I^{(i)}\times B(x_i,3/4)
 \;\text{ with }\; \widehat I^{(i)}=(s_i-1/4,t_i].
\]
For the cutoff that equals one on
$\widehat I^{(i)}\times B(x_i,3/4)$, we use the larger box
\par\begingroup
\setlength{\intextsep}{4pt}
\setlength{\abovecaptionskip}{4pt}
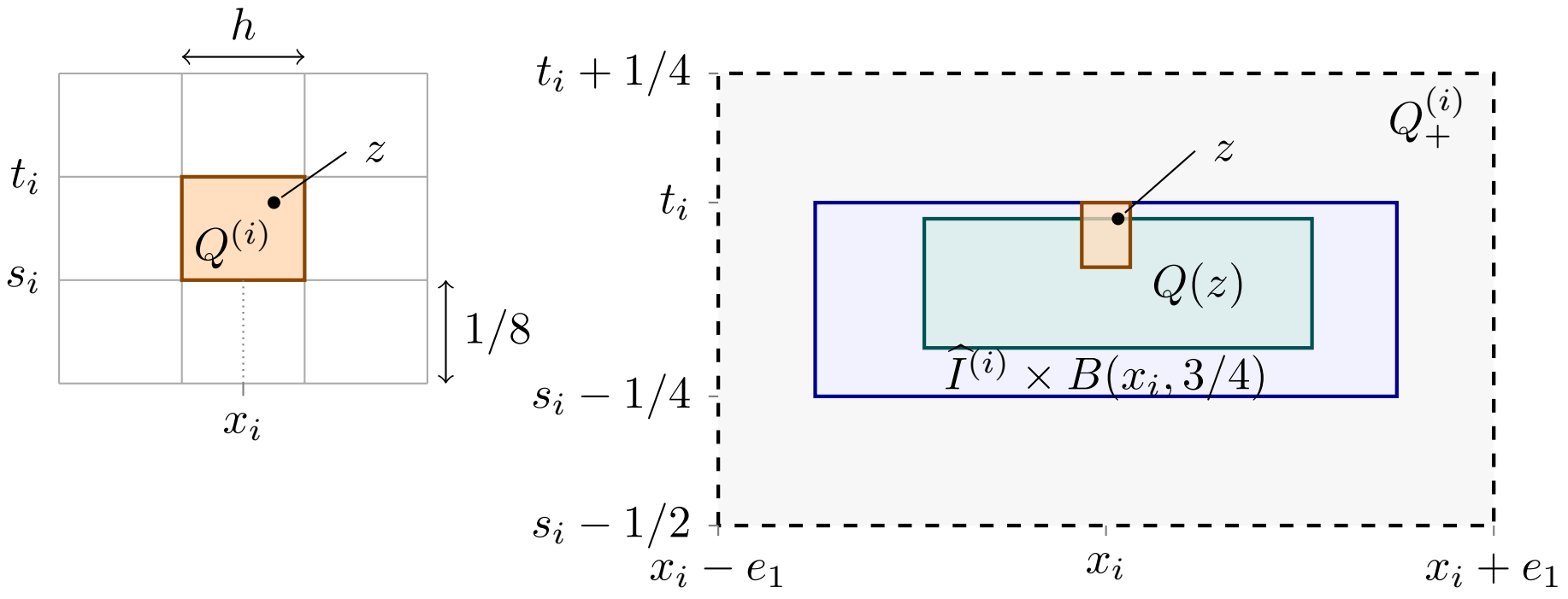
\begin{figure}[H]
\centering
\(\displaystyle Q_+^{(i)}=(s_i-1/2,t_i+1/4)\times B(x_i,1).\)\par\smallskip
\begin{tikzpicture}[font=\small,cell/.style={fill=orange!25,draw=orange!55!black,thick}]
 \begin{scope}[x=0.95cm,y=0.8cm,yshift=0.7cm]
  \coordinate (gridtop) at (0,3);
  \draw[step=1,gray!65,thin] (0,0) grid (3,3);
  \draw[cell] (1,1) rectangle (2,2);
  \node at (1.42,1.35) {$Q^{(i)}$};
  \draw[thin,shorten <=2pt] (1.75,1.75) -- (2.34,2.24) node[right] {$z$};
  \fill (1.75,1.75) circle (1.4pt);
  \node[left] at (0,1) {$s_i$};
  \node[left] at (0,2) {$t_i$};
  \draw[<->] (1,3.16) -- (2,3.16) node[midway,above] {$h$};
  \draw[<->] (3.15,0) -- (3.15,1) node[midway,right] {$1/8$};
  \draw[gray,densely dotted] (1.5,1) -- (1.5,0);
  \draw[gray] (1.5,0) -- (1.5,-0.12) node[below,text=black] {$x_i$};
 \end{scope}
 \begin{scope}[shift={(gridtop)},xshift=8.1cm,x=3cm,y=4cm,shift={(0,-0.375)}]
  \draw[fill=black!3,dashed,thick] (-1,-0.5) rectangle (1,0.375);
  \draw[fill=blue!5,draw=blue!55!black,thick] (-0.75,-0.25) rectangle (0.75,0.125);
  \draw[fill=teal!13,draw=teal!65!black,thick] (-0.46875,-0.15625) rectangle (0.53125,0.09375);
  \draw[cell,fill opacity=0.75] (-0.0625,0) rectangle (0.0625,0.125);
  \draw[thin,shorten <=2pt] (0.03125,0.09375) -- (0.23,0.225) node[right] {$z$};
  \fill (0.03125,0.09375) circle (1.4pt);
  \node at (0.83,0.29) {$Q_+^{(i)}$};
  \node at (0,-0.204) {$\widehat I^{(i)}\times B(x_i,3/4)$};
  \node at (0.24,-0.035) {$Q(z)$};
  \foreach \y/\tick in {-0.5/{s_i-1/2},-0.25/{s_i-1/4},0.125/{t_i},0.375/{t_i+1/4}}{
    \draw[gray] (-1.025,\y) -- (-1,\y);
    \node[left] at (-1.025,\y) {$\tick$};
  }
  \foreach \x/\tick in {-1/{x_i-e_1},0/{x_i},1/{x_i+e_1}}{
    \draw[gray] (\x,-0.5) -- (\x,-0.52);
    \node[below] at (\x,-0.52) {$\tick$};
  }
 \end{scope}
\end{tikzpicture}
\caption{The left panel shows an interior grid box $Q^{(i)}$ containing $z$,
with spatial mesh $h$ and time step $1/8$.
The right panel shows $Q(z)\subset\widehat I^{(i)}\times B(x_i,3/4)\subset Q_+^{(i)}$.
Here $e_1=(1,0,0)$ is the first coordinate unit vector.}
\label{fig:box-enlargements}
\end{figure}
\endgroup

The enlarged boxes have uniformly bounded overlap. Indeed, the spatial
grid has spacing $h\ge1/9$ in the periodic extension, and the time
intervals have length at most $7/8$ with starting points $1/8$ apart.
For nonnegative $g\in L^1(\mathcal Q_{T,R})$, extended by zero outside
$(0,T)$ in time, we obtain
\begin{equation}\label{eq:box-overlap}
 \sum_{i\in\mathcal I}\int_{Q_+^{(i)}} g
 \le C\int_{\mathcal Q_{T,R}} g,
\end{equation}
where the constant $C$ is independent of $R$ and $T$.

The time supremum in \eqref{eq:local-six} may occur at a different
time in each box. We therefore estimate it locally before summing.

\begin{lemma}\label{lem:box-sum}
Let $v$ be the energy solution of \eqref{eq:periodic-stokes} with forcing
tensor $f$. Then
\[
 \sum_{i\in\mathcal I}\mathbb E\sup_{s\in\widehat I^{(i)}}
     \|v(s)\|_{L^2(B(x_i,3/4))}^6
 \le C\mathbb E\|f\|_{L^2(\mathcal Q_{T,R})}^6,
\]
where the constant $C=C(\mu)$ is independent of $R$, $N$ and $T$.
\end{lemma}
\begin{proof}
With the pressures of Lemma~\ref{lem:box-velocity-pressure}, define
the drift flux $F$ and noise coefficients $G_j$ by
\[
 \begin{aligned}
 F&=(1+\mu)\nabla v+f-\tfrac{\mu}{2}
       \sum_j\nabla\widetilde\pi_j\otimes b_j^R-\pi I,\\
 G_j&=\sqrt{\mu}\,\Psol((b_j^R\cdot\nabla)v)
     =\sqrt{\mu}\big((b_j^R\cdot\nabla)v-\nabla\widetilde\pi_j\big).
 \end{aligned}
\]
Since $\tfrac12\sum_j(b_j^R\cdot\nabla)^2v=\Delta v$,
\eqref{eq:periodic-stokes} takes the unprojected It\^o form
\begin{equation}\label{eq:periodic-stokes-flux}
 dv=(\nabla\cdot F)\,ds+\sum_jG_j\,d\beta_s^j.
\end{equation}
Denote $G=(G_j)_j$. Since $\sum_j|b_j^R|^2=6$,
Lemmas~\ref{lem:global-energy-stokes} and \ref{lem:box-velocity-pressure} give
\[
 \|F\|_2+\|G\|_{L^2(\ell^2)}\le C\|f\|_2.
\]

Choose $0\le\chi_i\le1$ smooth, equal to one on $\widehat I^{(i)}\times B(x_i,3/4)$ and
supported in $Q_+^{(i)}$, with uniformly bounded first derivatives.
We apply It\^o's formula to the real-valued process
\[
 s\longmapsto\int_{B(x_i,1)}\chi_i(s,y)|v(s,y)|^2\,dy
\]
and then take the supremum over $s\in[0,T]$ to obtain
\[
 \begin{aligned}
 &\sup_{0\le s\le T}\int_{B(x_i,1)}\chi_i(s,y)|v(s,y)|^2\,dy\\
 \le{}& C\int_{Q_+^{(i)}}
   \bigl(|v|^2+|F||\nabla v|+|F||v|+|G|_{\ell^2}^2\bigr)\,dy\,dt\\
 &\quad+\sup_{0\le s\le T}\Bigl\lvert 2\sum_j\int_0^s
   \left(\int_{B(x_i,1)}\chi_i(t,y)v(t,y)\cdot G_j(t,y)\,dy\right)
   d\beta_t^j\Bigr\rvert .
 \end{aligned}
\]
Since the boxes $Q_+^{(i)}$ have uniformly bounded volume, Young's and
H\"older's inequalities give
\[
 \begin{aligned}
 &\int_{Q_+^{(i)}}
   \bigl(|v|^2+|F||\nabla v|+|F||v|+|G|_{\ell^2}^2\bigr)\,dy\,dt\\
 \le &C\left[
   \int_{Q_+^{(i)}}\bigl(|\nabla v|^2+|F|^2+|G|_{\ell^2}^2\bigr)\,dy\,dt
   +\left(\int_{Q_+^{(i)}}|v|^{10/3}\,dy\,dt\right)^{3/5}
   \right]=:\mathcal E_i(v,F,G).
 \end{aligned}
\]
Set $\beta=(\beta^j)_j$ and
\begin{equation}\label{eq:local-noise-integrand}
 M_i(t):=\Bigl(2\int_{B(x_i,1)}\chi_i(t,y)v(t,y)\cdot G_j(t,y)\,dy\Bigr)_j .
\end{equation}
We have proved
\[
 \sup_{0\le s\le T}\int_{B(x_i,1)}\chi_i(s,y)|v(s,y)|^2\,dy
 \le \mathcal E_i(v,F,G)
    +\sup_{0\le s\le T}\Bigl\lvert\int_0^s M_i(t)\cdot d\beta_t\Bigr\rvert .
\]
Since $\int_{Q_+^{(i)}}|G|_{\ell^2}^2\le\mathcal E_i(v,F,G)$,
Cauchy--Schwarz in \eqref{eq:local-noise-integrand} gives
\[
 \int_0^T\|M_i(t)\|_{\ell^2}^2\,dt
 \le 4\mathcal E_i(v,F,G)\sup_{0\le s\le T}
     \int_{B(x_i,1)}\chi_i(s,y)|v(s,y)|^2\,dy .
\]
The Burkholder--Davis--Gundy and Young inequalities now give
\[
 \begin{aligned}
 &\mathbb E\sup_{0\le s\le T}
    \Bigl(\int_{B(x_i,1)}\chi_i(s,y)|v(s,y)|^2\,dy\Bigr)^3\\
 \le{}& C\mathbb E\mathcal E_i(v,F,G)^3
    +C\mathbb E\Biggl[\mathcal E_i(v,F,G)^{3/2}\sup_{0\le s\le T}
       \Bigl(\int_{B(x_i,1)}\chi_i(s,y)|v(s,y)|^2\,dy\Bigr)^{3/2}\Biggr]\\
 \le{}& C'\mathbb E\mathcal E_i(v,F,G)^3
    +\tfrac12\mathbb E\sup_{0\le s\le T}
    \Bigl(\int_{B(x_i,1)}\chi_i(s,y)|v(s,y)|^2\,dy\Bigr)^3 .
 \end{aligned}
\]
Absorbing the last term yields
\begin{equation}\label{eq:weighted-energy-moment}
 \mathbb E\sup_{0\le s\le T}
    \Bigl(\int_{B(x_i,1)}\chi_i(s,y)|v(s,y)|^2\,dy\Bigr)^3
 \le C\mathbb E\mathcal E_i(v,F,G)^3 .
\end{equation}

Summing over $i$ and applying the overlap estimate \eqref{eq:box-overlap}
gives, $\mathbb P$-a.s.,
\[
 \begin{aligned}
 \sum_i\mathcal E_i(v,F,G)^3
 &\le C\left[
      \left(\sum_i\int_{Q_+^{(i)}}
      (|\nabla v|^2+|F|^2+|G|_{\ell^2}^2)\right)^3
      +\left(\sum_i\int_{Q_+^{(i)}}|v|^{10/3}\right)^{9/5}\right]\\
 &\le C\bigl(\|\nabla v\|_2^6+\|F\|_2^6
             +\|G\|_{L^2(\ell^2)}^6+\|v\|_{10/3}^6\bigr)\\
 &\le C\|f\|_2^6 .
 \end{aligned}
\]
Since $\chi_i=1$ on $\widehat I^{(i)}\times B(x_i,3/4)$,
summing \eqref{eq:weighted-energy-moment} over $i$ yields
\[
 \sum_{i\in\mathcal I}\mathbb E\sup_{s\in\widehat I^{(i)}}
     \|v(s)\|_{L^2(B(x_i,3/4))}^6
 \le C\mathbb E\Bigl[\sum_{i\in\mathcal I}\mathcal E_i(v,F,G)^3\Bigr]
 \le C\mathbb E\|f\|_{L^2(\mathcal Q_{T,R})}^6 .
\]
\end{proof}

To apply Lemma~\ref{lem:cylinder-point}, observe that the energy solution
restricts to a local weak solution on every $Q(z)$. The regularity in
Definition~\ref{def:local-weak-stokes}(1) follows from
Lemmas~\ref{lem:global-energy-stokes} and~\ref{lem:box-velocity-pressure}.
Since \eqref{eq:periodic-stokes-flux} includes both pressures, we may
test it against arbitrary $\varphi\in C_c^\infty(B(z);\mathbb R^3)$
to obtain the identity in part~(2).

\begin{proof}[Proof of Lemma~\ref{lem:periodic-six}]
Fix $i\in\mathcal I$ and $z\in Q^{(i)}$. Since
$Q(z)\subset\widehat I^{(i)}\times B(x_i,3/4)$, the velocity terms in
\eqref{eq:local-six} satisfy
\[
 \begin{aligned}
 &\Big\|\sup_{s\in I(z)}\|v(s)\|_{\underline L^2(B(z))}\Big\|_{L_\omega^6}^6
  +\Big\|\|v-\langle v\rangle_{B(z)}\|_{\underline L^2(Q(z))}\Big\|_{L_\omega^6}^6\\
 &\le C\mathbb E\sup_{s\in\widehat I^{(i)}}
       \|v(s)\|_{L^2(B(x_i,3/4))}^6 .
 \end{aligned}
\]
For the pressures, $L^2(B(z))\hookrightarrow H^{-1}(B(z))$ and
H\"older's inequality give
\[
 \begin{aligned}
 \|\pi-\langle\pi\rangle_{B(z)}\|_{\underline L^2(I(z);\underline H^{-1}(B(z)))}
      &\le C\|\pi\|_{L^2(Q(z))},\\
 \|\widetilde\pi-\langle\widetilde\pi\rangle_{B(z)}\|_{\underline L^3(I(z);\underline L^2(B(z);\ell^2))}
      &\le C\|\widetilde\pi\|_{L^{10/3}(Q(z);\ell^2)} .
 \end{aligned}
\]
Integrating the sixth power of \eqref{eq:local-six} over $z\in Q^{(i)}$ gives
\[
 \begin{aligned}
 \mathbb E\int_{Q^{(i)}}|v|^6
 \le C\Big[&
   \mathbb E\sup_{s\in\widehat I^{(i)}}
      \|v(s)\|_{L^2(B(x_i,3/4))}^6
   +\mathbb E\|\pi\|_{L^2(Q_+^{(i)})}^6\\
 &+\mathbb E\|\widetilde\pi\|_{L^{10/3}(Q_+^{(i)};\ell^2)}^6
   +\mathbb E\|f\|_{L^6(Q_+^{(i)})}^6\Big].
 \end{aligned}
\]
For $(p,h)=(2,\pi),(10/3,\widetilde\pi)$ and $(6,f)$, the overlap estimate
\eqref{eq:box-overlap} gives
\[
 \sum_i\|h\|_{L^p(Q_+^{(i)})}^6
 \le \left(\sum_i\int_{Q_+^{(i)}}|h|^p\right)^{6/p}
 \le C\|h\|_{L^p(\mathcal{Q}_{T,R})}^6 .
\]
Summing the preceding local bound over $i$ and using
Lemma~\ref{lem:box-sum}, we obtain
\begin{align*}
 \mathbb E\int_{\mathcal{Q}_{T,R}}|v|^6
 &\le C\left(\mathbb E\|f\|_2^6+\mathbb E\|\pi\|_2^6
       +\mathbb E\|\widetilde\pi\|_{L^{10/3}(\ell^2)}^6
       +\mathbb E\int_{\mathcal{Q}_{T,R}}|f|^6\right)\\
 &\le C\left(\mathbb E\|f\|_{L^2(\mathcal{Q}_{T,R})}^6
                         +\mathbb E\int_{\mathcal{Q}_{T,R}}|f|^6\right),
\end{align*}
where the last inequality uses Lemma~\ref{lem:box-velocity-pressure}.
This proves \eqref{eq:rescaled-six}.
\end{proof}

\section{The critical Stokes estimate}\label{sec:critical-stokes}
Fix $\mu,a>0$. We prove Theorem~\ref{thm:linear} first on
$\mathcal Q=(0,2)\times\mathbb T^3$ for zero initial velocity.
All constants in this section are independent of $N$.

\subsection{Divergence forcing on a finite interval}
We shall interpolate Corollary~\ref{cor:forcing-five-six} with the
energy bound in Lemma~\ref{lem:box-velocity-pressure}. The full mixed-norm
spaces used for interpolation contain fields that need not be progressively
measurable. We therefore first project onto progressively measurable fields.

\begin{lemma}[Progressive projection]\label{lem:progressive-projection}
Let $1<s<\infty$. The formula
\[
 (\Pi f)(t,x)=\mathbb E[f(t,x)\mid\mathcal F_t],
 \qquad\text{for a.e. }(t,x)\in\mathcal Q,
\]
defines a bounded linear projection from $L^5_\omega L^s_{t,x}(\mathcal Q)$
onto $L^5_{\mathcal F}(\Omega;L^s(\mathcal Q))$. More precisely,
\[
 \|\Pi f\|_{L^5_\omega L^s_{t,x}(\mathcal Q)}
 \le C\|f\|_{L^5_\omega L^s_{t,x}(\mathcal Q)},
\]
where $C=C(s)$.
\end{lemma}
\begin{proof}
As in the proof of \cite[(9.26)]{Agresti2026}, we take a progressively
measurable version of $\Pi f$. Since $\Pi f=f$ for progressively
measurable $f$, it suffices to prove the norm estimate.
By density, we may assume that $f$ is bounded.

Suppose first that $1<s<5$ and set $p=5/s$. For every nonnegative
$g\in L^{p'}(\Omega)$, conditional Jensen's inequality gives
\[
 \begin{aligned}
 \mathbb E\!\left[g\int_{\mathcal Q}|\Pi f|^s\right]
 &\le \mathbb E\int_{\mathcal Q}\mathbb E[g\mid\mathcal F_t]\,|f|^s
 \le \mathbb E\!\left[
      \sup_{0\le t\le2}\mathbb E[g\mid\mathcal F_t]\int_{\mathcal Q}|f|^s\right]\\
 &\le C\|g\|_{L^{p'}(\Omega)}\|f\|_{L^5_\omega L^s_{t,x}(\mathcal Q)}^s,
 \end{aligned}
\]
where the last inequality follows from H\"older's inequality and Doob's
maximal inequality. Duality in $L^p(\Omega)$ gives the desired bound.

For $s=5$, the estimate follows by integrating conditional Jensen's
inequality over $\Omega\times\mathcal Q$.

Finally, if $s>5$, then $s'<5/4$. The first argument with $5$ replaced
by $5/4$ shows that $\Pi$ is bounded on
$L^{5/4}_\omega L^{s'}_{t,x}(\mathcal Q)$. The result follows by duality
from the identity
\[
 \mathbb E\int_{\mathcal Q}(\Pi f)h
 =\mathbb E\int_{\mathcal Q} f(\Pi h). \qedhere
\]
\end{proof}

\begin{lemma}[Real interpolation of Bochner spaces]\label{lem:real-interpolation}
Let $p\in(1,\infty)$, let $X_1\hookrightarrow X_0$ be Banach spaces,
and write $L^p_\omega X_i=L^p(\Omega;X_i)$. For
$0<\theta,\eta<1$, real interpolation gives
\[
 (L^p_\omega X_0,L^p_\omega X_1)_{\theta,p}
 =L^p\big(\Omega;(X_0,X_1)_{\theta,p}\big)
\]
and
\[
 \Big(L^p_\omega X_0,
      (L^p_\omega X_0,L^p_\omega X_1)_{\theta,1}\Big)_{\eta,p}
 =(L^p_\omega X_0,L^p_\omega X_1)_{\eta\theta,p}.
\]
Let $Z$ be a Banach space. If
$U:L^p_\omega X_0\cap L^p_\omega X_1\to Z$ is linear and
\[
 \|Uf\|_Z
 \le C\|f\|_{L^p_\omega X_0}^{1-\theta}
       \|f\|_{L^p_\omega X_1}^{\theta},
\]
then $U$ extends to a bounded operator
\begin{equation}\label{eq:j-method-extension}
 U:(L^p_\omega X_0,L^p_\omega X_1)_{\theta,1}\longrightarrow Z.
\end{equation}
\end{lemma}
\begin{proof}
The identities follow from the Bochner space interpolation formula
and the reiteration theorem \cite[Chapter 5 and Theorem 3.5.3]{Bergh+Lofstrom1976}.
For \eqref{eq:j-method-extension}, put $E_i=L^p_\omega X_i$.
By the definition of $J$ in Section~\ref{subsec:notation},
for $g\in E_0\cap E_1$ and $t>0$,
\[
 \|Ug\|_Z
 \le C\|g\|_{E_0}^{1-\theta}\|g\|_{E_1}^{\theta}
 \le Ct^{-\theta}J(t,g;E_0,E_1).
\]
Thus, for any finite decomposition $f=\sum_k g_k$ in $E_0\cap E_1$,
\[
 \|Uf\|_Z\le\sum_k\|Ug_k\|_Z
 \le C\sum_k2^{-k\theta}J(2^k,g_k;E_0,E_1).
\]
On $E_0\cap E_1$, the infimum of the last sum over finite
decompositions is equivalent to $\|f\|_{(E_0,E_1)_{\theta,1}}$
by the discrete $J$-method \cite[Chapter 3]{Bergh+Lofstrom1976}.
Density now gives \eqref{eq:j-method-extension}.
\end{proof}

\begin{lemma}[Critical estimate for the forcing]\label{lem:local-forcing}
For every progressively measurable forcing tensor
$f\in L^5_\omega L^{5/2}_{t,x}(\mathcal Q)$, it holds that
\[
 \|T_{\mu,N}f\|_{L^5_\omega L^5_{t,x}(\mathcal Q)}
 \le C\|f\|_{L^5_\omega L^{5/2}_{t,x}(\mathcal Q)},
\]
where the constant $C=C(\mu,a)$ is independent of $N$.
\end{lemma}
\begin{proof}
Set $U=T_{\mu,N}\Pi$ and abbreviate
$L^5_\omega L^s_{t,x}(\mathcal Q)$ to $L^5_\omega L^s_{t,x}$.
By Corollary~\ref{cor:forcing-five-six} and
Lemma~\ref{lem:progressive-projection},
\[
 \|Uf\|_{L^5_\omega L^6_{t,x}}
 \le C\|f\|_{L^5_\omega L^2_{t,x}}^{3/5}
               \|f\|_{L^5_\omega L^6_{t,x}}^{2/5}.
\]
Lemma~\ref{lem:box-velocity-pressure} with $R=1$, $T=2$ and
\eqref{eq:j-method-extension} with $\theta=2/5$ give, respectively,
the bounded maps
\[
 \begin{aligned}
 U&:L^5_\omega L^2_{t,x}\longrightarrow L^5_\omega L^{10/3}_{t,x},\\
 U&:(L^5_\omega L^2_{t,x},L^5_\omega L^6_{t,x})_{2/5,1}
       \longrightarrow L^5_\omega L^6_{t,x}.
 \end{aligned}
\]
We interpolate with parameter $3/4$ to obtain the target exponent $5$.
Lemma~\ref{lem:real-interpolation} and the Lorentz space identity
$(L^{s_0},L^{s_1})_{\theta,5}=L^{s,5}$, where
$1/s=(1-\theta)/s_0+\theta/s_1$, give
\[
 \left\{
 \begin{aligned}
 &\Big(L^5_\omega L^2_{t,x},
       (L^5_\omega L^2_{t,x},L^5_\omega L^6_{t,x})_{2/5,1}\Big)_{3/4,5}
     =(L^5_\omega L^2_{t,x},L^5_\omega L^6_{t,x})_{3/10,5}
       =L^5_\omega L^{5/2,5}_{t,x},\\
 &(L^5_\omega L^{10/3}_{t,x},L^5_\omega L^6_{t,x})_{3/4,5}
     =L^5_\omega L^{5,5}_{t,x}=L^5_\omega L^5_{t,x}.
 \end{aligned}
 \right.
\]
Hence $U$ is bounded as a map
\[
 U:L^5_\omega L^{5/2,5}_{t,x}\longrightarrow L^5_\omega L^5_{t,x}.
\]
The embedding $L^{5/2}\hookrightarrow L^{5/2,5}$ and the identity
$Uf=T_{\mu,N}f$ for progressive $f$ prove the claim.
\end{proof}

\begin{remark}
Even for progressive $f$, the terms in an interpolation decomposition
of $f$ need not be progressive. The projection $\Pi$ makes each term
an admissible input for $T_{\mu,N}$ while leaving $f$ unchanged.
\end{remark}

\subsection{The initial velocity and the infinite time interval}

To apply Lemma~\ref{lem:local-forcing} with zero initial velocity at
time $-1$, we first extend the Brownian motions to $[-1,\infty)$.
Let $(\widehat W^j)_j$ be independent Brownian motions on $[0,1]$,
independent of $\mathcal F$. Define
\[
 \overline W_s^j=
 \begin{cases}
  \widehat W_{s+1}^j,&-1\le s\le0,\\
  \widehat W_1^j+W_s^j,&s\ge0.
 \end{cases}
\]
Let $(\Omega_-,\mathcal F_-,(\mathcal F^-_r)_{0\le r\le1},\mathbb P_-)$
be the Wiener space carrying $(\widehat W^j)_j$. On the product space
\[
 (\overline\Omega,\overline{\mathcal F},\overline{\mathbb P})
 :=(\Omega_-\times\Omega,\mathcal F_-\otimes\mathcal F,
                    \mathbb P_-\otimes\mathbb P),
\]
we use the filtration
\[
 \overline{\mathcal F}_s=
 \begin{cases}
  \mathcal F^-_{s+1}\otimes\mathcal F_0,&-1\le s\le0,\\
  \mathcal F^-_1\otimes\mathcal F_s,&s>0.
 \end{cases}
\]
Then $(\overline W^j)_j$ are Brownian motions on $[-1,\infty)$.

We choose a deterministic forcing tensor $G$ on $[-1,0]$ so that
the velocity at time zero has expectation $u_0$. Let $\chi$ be a smooth cutoff
with $\chi(-1)=0$ and $\chi(0)=1$. For $-1\le s<0$, we prescribe
the mean velocity $m$ and the forcing tensor $G$ by
\begin{equation}\label{eq:initial-lifting-data}
 \left\{
 \begin{aligned}
 z(s)&=e^{(-s)(1+\mu)\Delta}u_0,\qquad m(s)=\chi(s)z(s),\\
 G(s)&=\nabla\Delta^{-1}\big(m'(s)+\mathcal A_N m(s)\big).
 \end{aligned}
 \right.
\end{equation}
Then $m(0)=u_0$ by continuity. Extend $G$ by zero to $[0,1]$ and
let $V$ be the energy solution of
\begin{equation}\label{eq:initial-lifting-equation}
 dV=\big[-\mathcal A_N V+\Psol(\nabla\cdot G)\big]\,ds
     +\sqrt{\mu}\sum_jB_jV\,d\overline W_s^j,
 \qquad V(-1)=0,
\end{equation}
on $[-1,1]$. For a random variable $X$ on $\overline\Omega$, we average
only over the noise before time zero by setting
\[
 (\mathbb E_-X)(\omega)
 :=\int_{\Omega_-}X(\omega_-,\omega)\,d\mathbb P_-(\omega_-).
\]
\begin{lemma}[Estimate for the initial velocity]\label{lem:local-trace}
For every deterministic mean-zero $u_0\in H^{1/2}_\sigma$, the
homogeneous Stokes solution satisfies
\[
 \|S_{\mu,N}u_0\|_{L^5(\Omega\times D_1)}
 \le C\|u_0\|_{H^{1/2}},
\]
where the constant $C=C(\mu,a)$ is independent of $N$.
\end{lemma}
\begin{proof}
We first bound $G$ uniformly in $N$.
Since $z'=-(1+\mu)\Delta z$, \eqref{eq:initial-lifting-data} gives
\[
 G=\nabla\Delta^{-1}\big(\chi' z+\chi(\mathcal A_N-(1+\mu)\Delta)z\big),
 \qquad \nabla\cdot G=m'+\mathcal A_N m.
\]
The heat energy estimates give
\[
 \|z\|_{L^\infty_s\dot H^{1/2}}\le\|u_0\|_{\dot H^{1/2}}
 \quad\text{and}\quad
 \|z\|_{L^2_s\dot H^{3/2}}\le[2(1+\mu)]^{-1/2}\|u_0\|_{\dot H^{1/2}}.
\]
Since $\nabla\cdot b_j=0$, we have
\[
 B_j^2z=\Psol\nabla\cdot\big((B_jz)\otimes b_j\big).
\]
The $L^{5/2}$ boundedness of $\Psol$ and
$\nabla\Delta^{-1}\Psol\nabla\cdot$ gives
\[
 \begin{aligned}
 \|\nabla\Delta^{-1}\mathcal A_N z\|_{5/2}
 &\le \|\nabla z\|_{5/2}
      +C\mu\sum_j\|b_j\|_\infty\|B_jz\|_{5/2}\\
 &\le \Big(1+C\mu\sum_j\|b_j\|_\infty^2\Big)\|\nabla z\|_{5/2}
 \le C(1+\mu)\|\nabla z\|_{5/2},
 \end{aligned}
\]
where the last inequality uses the identity
\[
 \sum_j\|b_j\|_\infty^2=24\sum_{k\in K_N^+}(\theta_k^N)^2=12,
\]
which follows from \eqref{eq:fourier-weights} and \eqref{eq:real-transport-fields}.
Using $H^{3/10}\hookrightarrow L^{5/2}$ and Sobolev interpolation
with parameter $4/5$, we obtain
\[
 \begin{aligned}
 \|G\|_{L^{5/2}_{s,x}}
 &\le C\|u_0\|_2+C(1+\mu)\|z\|_{L_s^{5/2}\dot H^{13/10}}\\
 &\le C\|u_0\|_2+C(1+\mu)
       \|z\|_{L^\infty_s\dot H^{1/2}}^{1/5}
       \|z\|_{L^2_s\dot H^{3/2}}^{4/5}
 \le C(1+\mu)^{3/5}\|u_0\|_{H^{1/2}} .
 \end{aligned}
\]

The bound on $G$ ensures existence and uniqueness in
\eqref{eq:initial-lifting-equation} by Lemma~\ref{lem:global-energy-stokes}
after shifting time by one. On $[-1,0]$ the mean of $V$ solves
\[
 (\partial_s+\mathcal A_N)\mathbb E_-V=(\partial_s+\mathcal A_N)m,\qquad
 \mathbb E_-V(-1)=m(-1)=0 .
\]
Hence $\mathbb E_-V=m$ and in particular $\mathbb E_-V(0)=u_0$.

On $[0,1]$, we have $G=0$ and $d\overline W_s^j=dW_s^j$.
Taking $\mathbb E_-$ in \eqref{eq:initial-lifting-equation} gives the homogeneous
Stokes equation with initial velocity $\mathbb E_-V(0)=u_0$.
By uniqueness, $\mathbb E_-V=S_{\mu,N}u_0$ on $[0,1]$.

Jensen's inequality and Lemma~\ref{lem:local-forcing} applied to
$t\mapsto V(t-1)$ on $[0,2]$ yield
\[
 \begin{aligned}
 \|S_{\mu,N}u_0\|_{L^5(\Omega\times D_1)}
 &=\|\mathbb E_-V\|_{L^5(\Omega\times D_1)}
 \le \|V\|_{L^5(\overline\Omega\times D_1)}\\
 &\le C\|G\|_{L^{5/2}_{s,x}}
 \le C\|u_0\|_{H^{1/2}} .
 \end{aligned}
\]
\end{proof}

\begin{proof}[Proof of Theorem~\ref{thm:linear}]
For data $u_0,f$ as in the theorem on $D_\infty$, set
$u=S_{\mu,N}u_0+T_{\mu,N}f$. We first claim that
\begin{equation}\label{eq:stokes-half-line}
 \|u\|_{L^5(\Omega\times D_\infty)}
 \le C\big(\|u_0\|_{H^{1/2}}
             +\|f\|_{L^5(\Omega;L^{5/2}(D_\infty))}\big),
\end{equation}
where the constant $C=C(\mu,a)$ is independent of $N$.
To localize in time we need an integrable bound for the cutoff error.
The variational It\^o formula and the skew-symmetry of each $B_j$ give
\[
 \frac12\frac{d}{dt}\|u\|_2^2+\|\nabla u\|_2^2
       =-\int_{\mathbb T^3} f:\nabla u .
\]
Young's and Poincar\'e's inequalities give, pathwise, for some $c>0$,
\[
 \|u(t)\|_2^2\le e^{-ct}\|u_0\|_2^2+
              C\int_0^t e^{-c(t-s)}\|f(s)\|_2^2\,ds .
\]
Young's convolution inequality in $L^{5/4}_t$ on the half-line yields
\begin{equation}\label{eq:stokes-lower-order}
 \|u\|_{L^{5/2}_tL^2_x}
 \le C\big(\|u_0\|_2+\|f\|_{L^{5/2}(D_\infty)}\big).
\end{equation}

For $n\ge1$, choose a smooth cutoff $\eta_n$ on $I_n=(n-1,n+1)$,
vanishing near $n-1$ and equal to one on $[n,n+1)$, with
$|\eta_n|+|\eta'_n|\le C$. Then $\eta_n u$ has zero initial value
at $n-1$ and forcing tensor
\[
 J_n=\eta_n f+\eta'_n\nabla\Delta^{-1}u .
\]
Here $\nabla\cdot(\nabla\Delta^{-1}u)=u$ since $u$ has mean zero, and
$\|\nabla\Delta^{-1}u(t)\|_{5/2}\le C\|u(t)\|_2$ by Sobolev embedding.
The increments $W^j_{n-1+t}-W^j_{n-1}$ are Brownian motions in the
shifted filtration, so Lemma~\ref{lem:local-forcing} gives
\[
 \mathbb E\int_n^{n+1}\!\int_{\mathbb T^3}|u|^5
      \le C\,\mathbb E\Bigl(\int_{D_{I_n}}|J_n|^{5/2}\Bigr)^2 .
\]
Since each time belongs to at most two intervals $I_n$,
\eqref{eq:stokes-lower-order} and the elliptic bound give
\[
 \begin{aligned}
 \sum_{n\ge1}\Bigl(\int_{D_{I_n}}|J_n|^{5/2}\Bigr)^2
 &\le \Bigl(\sum_{n\ge1}\int_{D_{I_n}}|J_n|^{5/2}\Bigr)^2\\
 &\le C\bigl(\|f\|_{L^{5/2}(D_\infty)}^5+\|u\|_{L^{5/2}_tL^2_x}^5\bigr)\\
 &\le C\bigl(\|f\|_{L^{5/2}(D_\infty)}^5+\|u_0\|_2^5\bigr).
 \end{aligned}
\]
Taking expectations bounds the contribution of $t\ge1$ in
\eqref{eq:stokes-half-line}. On $D_1$ we apply
Lemmas~\ref{lem:local-forcing} and~\ref{lem:local-trace} by linearity,
extending $f|_{D_1}$ by zero to $\mathcal Q$.
This proves \eqref{eq:stokes-half-line}.

Taking $f=0$ and $u_0=0$ in turn gives \eqref{eq:linear-endpoints}
on the half-line. For finite $T$, extend $f$ by zero beyond $T$ and
use uniqueness on $[0,T]$.
\end{proof}

\section{High-probability global existence for critical data}\label{sec:rough-data}
We first compare two solutions driven by the same noise up to a
common $L^5$ stopping time.

\begin{lemma}\label{lem:stopped-stability}
Fix $\mu,\Lambda>0$ and let $u_0,v_0\in\dot H^{1/2}_\sigma(\mathbb T^3)$
be deterministic initial velocities with spatial mean zero.
For each $N\ge1$, let $u$ and $v$ be the maximal local strong solutions
of \eqref{eq:ns} from $u_0$ and $v_0$, driven by the same Brownian motions.
Write $\tau_*=\tau_N(u_0)\wedge\tau_N(v_0)$ and define the stopping time
\[
 \rho=\inf\{0<t<\tau_*:
       \max(\|u\|_{L^5(D_t)},\|v\|_{L^5(D_t)})\ge \Lambda\},
 \qquad \inf\varnothing=\infty .
\]
Then
\begin{equation}\label{eq:stability-ns}
 \left(\mathbb E\int_0^\rho\!\!\int_{\mathbb T^3}|u-v|^5\right)^{1/5}
 \le C\|u_0-v_0\|_{H^{1/2}},
\end{equation}
where the constant $C=C(\mu,a,\Lambda)$ is independent of $N$, $u_0$ and $v_0$.
\end{lemma}

\begin{proof}
Fix $0<T<\infty$ and set $\rho_T=\rho\wedge T$.
By the blow-up criterion in Proposition~\ref{prop:serrin}, on
$\{\tau_*<\infty\}$ we have
\[
 \lim_{t\uparrow\tau_*}\|u\|_{L^5(D_t)}=\infty
 \quad\text{or}\quad
 \lim_{t\uparrow\tau_*}\|v\|_{L^5(D_t)}=\infty,
 \qquad \mathbb P\text{-a.s.}
\]
By continuity, at least one of these norms reaches $\Lambda$ before $\tau_*$.
Thus $\rho_T<\tau_*$, $\mathbb P$-a.s.

Let $C_0=C_0(\mu,a)$ be the constant in \eqref{eq:linear-endpoints}, so that
\[
 \left\{
 \begin{aligned}
 &\|S_{\mu,N}(u_0-v_0)\|_{L^5(\Omega\times D_T)}
 \le C_0\|u_0-v_0\|_{H^{1/2}},\\
 &\|T_{\mu,N}f\|_{L^5(\Omega\times D_T)}
 \le C_0\|f\|_{L^5(\Omega;L^{5/2}(D_T))}.
 \end{aligned}
 \right.
\]
We divide $(0,\rho_T]$ into finitely many subintervals $I_j$ so that
on each $I_j$ we have
\begin{equation}\label{eq:interval-smallness}
 \max\bigl\{\|u\|_{L^5(D_{I_j})},\|v\|_{L^5(D_{I_j})}\bigr\}\le\delta .
\end{equation}
More precisely, define
\[
 A(t)=\int_0^{t\wedge\rho_T}\!\!\int_{\mathbb T^3}
          (|u(s,x)|^5+|v(s,x)|^5)\,dx\,ds .
\]
The process $A$ is continuous, adapted and bounded by $2\Lambda^5$.
With $\delta=(4C_0)^{-1}$, set
$J=1+\lceil 2\Lambda^5/\delta^5\rceil$, $\zeta_0=0$, and
\[
 \zeta_j=\rho_T\wedge\inf\{t\ge0:A(t)\ge j\delta^5\},
 \qquad I_j=(\zeta_{j-1},\zeta_j],\qquad 1\le j\le J .
\]
Then $\zeta_J=\rho_T$, and \eqref{eq:interval-smallness} holds for
$1\le j\le J$ since $A(\zeta_j)-A(\zeta_{j-1})\le\delta^5$.

Set $w=u-v$ and $F=F(u,v):=u\otimes u-v\otimes v$. On $[0,\tau_*)$,
\[
 dw=\bigl[\Delta w-\Psol(\nabla\cdot F)\bigr]\,dt
       +\sqrt{\mu}\sum_j B_jw\circ dW^j,\qquad w(0)=u_0-v_0 .
\]
Applying H\"older's inequality to $F=w\otimes u+v\otimes w$ and
using \eqref{eq:interval-smallness}, we obtain the pathwise bound
\[
 \|F\|_{L^{5/2}(D_{I_j})}
 \le \bigl(\|u\|_{L^5(D_{I_j})}+\|v\|_{L^5(D_{I_j})}\bigr)
      \|w\|_{L^5(D_{I_j})}
 \le 2\delta\|w\|_{L^5(D_{I_j})}.
\]
Each $\mathbf1_{I_i}F$ is progressive when extended by zero.
By \eqref{eq:stokes-maps}, linearity and uniqueness up to $\zeta_j$,
\[
 w=S_{\mu,N}(u_0-v_0)-\sum_{i=1}^j T_{\mu,N}(\mathbf1_{I_i}F)
 \qquad\text{on }I_j .
\]
Using \eqref{eq:linear-endpoints}, the pathwise bound above and
$2C_0\delta=1/2$, we obtain
\[
 \begin{aligned}
 \|\mathbf1_{I_j}w\|_{L^5(\Omega\times D_T)}
 &\le C_0\|u_0-v_0\|_{H^{1/2}}
   +C_0\sum_{i=1}^j
     \|\mathbf1_{I_i}F\|_{L^5(\Omega;L^{5/2}(D_T))}\\
 &\le C_0\|u_0-v_0\|_{H^{1/2}}
   +\tfrac12\sum_{i=1}^j\|\mathbf1_{I_i}w\|_{L^5(\Omega\times D_T)} .
 \end{aligned}
\]
Absorbing the term with $i=j$ and arguing by induction, we obtain
\[
 \|\mathbf1_{I_j}w\|_{L^5(\Omega\times D_T)}
 \le 2^j C_0\|u_0-v_0\|_{H^{1/2}} .
\]
Summing over the disjoint intervals gives
\[
 \mathbb E\int_0^{\rho_T}\!\!\int_{\mathbb T^3}|w|^5\,dx\,ds
 =\sum_{j=1}^J\|\mathbf1_{I_j}w\|_{L^5(\Omega\times D_T)}^5
 \le J\,2^{5J}C_0^5\|u_0-v_0\|_{H^{1/2}}^5 .
\]
Both $C_0$ and $J$ are independent of $N$ and $T$. Letting $T\uparrow\infty$
gives \eqref{eq:stability-ns} by monotone convergence.
\end{proof}

For the comparison with the deterministic flow, set
$\nu=1+3\mu/5$ and $M=\|u_0\|_{\dot H^{1/2}}$.
By Parseval's identity,
\[
 \|P_{\le K}u_0\|_{\dot H^{1/2}}\le M,\qquad
 \|u_0-P_{\le K}u_0\|_{H^{1/2}}\longrightarrow0
 \quad\text{as }K\to\infty .
\]
Only the $L^5$ bound in the next lemma needs to be uniform in $K$.

\begin{lemma}\label{lem:det-comparison}
Suppose $\nu\ge c_*M$ for a sufficiently large constant $c_*$.
For each $K$, equation~\eqref{eq:det-comparison} has a unique global
smooth solution $v_K\in L^6(D_\infty)$ satisfying
\begin{equation}\label{eq:det-5}
       \|v_K\|_{L^5(D_\infty)}\le B:=C\nu^{-1/5}M
       \qquad\text{for all }K,
\end{equation}
where the constant $C$ is independent of $K$ and $\nu$.
\end{lemma}

\begin{proof}
Since $\|P_{\le K}u_0\|_{\dot H^{1/2}}\le M\le\nu/c_*$, the periodic small-data
result of Benameur and Selmi \cite[Proposition 3.1 and (3.8)]{Benameur+Selmi2014}
gives a unique global solution $v_K$ satisfying, for every $t\ge0$,
\[
 \|v_K(t)\|_{\dot H^{1/2}}^2
 +\nu\int_0^t\|v_K(s)\|_{\dot H^{3/2}}^2\,ds
 \le \|P_{\le K}u_0\|_{\dot H^{1/2}}^2\le M^2 .
\]
The solution is smooth since $P_{\le K}u_0$ is a trigonometric polynomial.
By $\dot H^{9/10}\hookrightarrow L^5$ and Sobolev interpolation,
\[
 \|v_K\|_{L^5(D_\infty)}^5
 \le C\sup_t\|v_K(t)\|_{\dot H^{1/2}}^3
            \int_0^\infty\|v_K(t)\|_{\dot H^{3/2}}^2\,dt
 \le C\nu^{-1}M^5 .
\]
For the $L^6$ bound, fix $K$. By Sobolev embedding,
\[
 \|v_K\|_3\le C\|v_K\|_{\dot H^{1/2}}\le CM .
\]
Testing against $-\Delta v_K$ and using
$\|\nabla v_K\|_6\le C\|\Delta v_K\|_2$ gives
\[
 \begin{aligned}
 \tfrac12\frac{d}{dt}\|\nabla v_K\|_2^2+\nu\|\Delta v_K\|_2^2
 &=\big((v_K\cdot\nabla)v_K,\Delta v_K\big)_2\\
 &\le \|v_K\|_3\|\nabla v_K\|_6\|\Delta v_K\|_2
 \le CM\|\Delta v_K\|_2^2 .
 \end{aligned}
\]
Choose $c_*$ so that $CM\le\nu/2$. Then
\[
 \sup_{t\ge0}\|\nabla v_K(t)\|_2\le\|\nabla P_{\le K}u_0\|_2.
\]
The $L^2$ energy identity also gives
\begin{equation}\label{eq:det-comparison-dissipation}
 2\nu\int_0^\infty\|\nabla v_K(t)\|_2^2\,dt\le\|P_{\le K}u_0\|_2^2.
\end{equation}
By the mean-zero Sobolev inequality,
\[
 \begin{aligned}
 \int_0^\infty\|v_K(t)\|_6^6\,dt
 &\le C\sup_{t\ge0}\|\nabla v_K(t)\|_2^4
          \int_0^\infty\|\nabla v_K(t)\|_2^2\,dt\\
 &\le C\nu^{-1}\|\nabla P_{\le K}u_0\|_2^4\|P_{\le K}u_0\|_2^2<\infty .
 \end{aligned}
\]
\end{proof}

Fix a smooth $\phi:[0,\infty)\to[0,1]$ equal to one on $[0,1]$
and zero on $[2,\infty)$.
For $A>0$, set
\[
 \Phi_A(t,w)=\phi\big(A^{-1}\|w\|_{L^6(D_t)}\big).
\]
For a common initial velocity $y$, consider the cutoff equations
\begin{subequations}\label{eq:cutoff-comparison}
\begin{equation}
 dV^N = \big[\Delta V^N-\Phi_A(t,V^N)\Psol\big(\nabla\cdot(V^N\otimes V^N)\big)\big]\,dt
       +\sqrt{\mu}\sum_j B_jV^N\circ dW^j,\qquad V^N(0)=y,
\end{equation}
and
\begin{equation}
 \partial_t Z = \nu\Delta Z-\Phi_A(t,Z)\Psol\big(\nabla\cdot(Z\otimes Z)\big),
 \qquad Z(0)=y.
\end{equation}
\end{subequations}

For fixed $A$ we use Agresti's homogenization result in the
subcritical space $L^6(D_\infty)$.

\begin{lemma}\label{lem:agresti-cutoff}
Fix $\mu,A>0$ and a deterministic smooth initial velocity $y$.
The cutoff equations \eqref{eq:cutoff-comparison} have unique global
solutions $V^N$ and $Z$ in
\[
 L^3(0,T;W^{1,3}(\mathbb T^3))\cap L^6(D_T)
 \qquad\text{for every }0<T<\infty,\quad\mathbb{P}\text{-a.s.}
\]
Moreover,
\[
 \lim_{N\to\infty}\mathbb P\big\{\|V^N-Z\|_{L^6(D_\infty)}>\delta\big\}=0
 \qquad\text{for every }\delta>0 .
\]
For each $N$, $\mathbb P$-a.s.,
\begin{equation}\label{eq:cutoff-energy}
 \|V^N(t)\|_2^2+2\int_0^t\|\nabla V^N(s)\|_2^2\,ds=\|y\|_2^2
 \qquad\text{for all }t\ge0 .
\end{equation}
\end{lemma}

\begin{proof}
The well-posedness and convergence assertions follow from
\cite[Lemma 10.1 and Theorem 10.2]{Agresti2026}, respectively.
Since $\Phi_A(t,w)$ is independent of $x$, incompressibility gives
\[
 \int_{\mathbb T^3}\Phi_A(t,w)\,((w\cdot\nabla)w)\cdot w\,dx=0 .
\]
Together with $(B_jw,w)_2=0$ for each $j$, this gives the energy
identity.
\end{proof}

We now use the $L^6$ convergence in Lemma~\ref{lem:agresti-cutoff}
to remove the cutoff and compare $u_K^N$ with $v_K$ in $L^5(D_\infty)$.

\begin{lemma}\label{lem:smooth-global}
Fix $K\ge1$ and suppose $\nu\ge c_*M$. Let $v_K$ be the deterministic
solution from Lemma~\ref{lem:det-comparison} and let $u_K^N$ be the
maximal local strong solution of \eqref{eq:ns} with the same initial
velocity $P_{\le K}u_0$. Then, for every $\delta>0$,
\begin{equation}\label{eq:smooth-good}
 \lim_{N\to\infty}\mathbb P\bigl\{\tau_N(P_{\le K}u_0)=\infty,\quad
        \|u_K^N-v_K\|_{L^5(D_\infty)}<\delta\bigr\}=1 .
\end{equation}
In particular, $\mathbb P(\Omega_{K,N}^{\mathrm{glob}})\to1$ as $N\to\infty$.
\end{lemma}

\begin{proof}
Since $v_K\in L^6(D_\infty)$ by Lemma~\ref{lem:det-comparison}, we set
\[
 A_K:=1+\|v_K\|_{L^6(D_\infty)} .
\]
Let $V_K^N$ be the stochastic cutoff solution in
\eqref{eq:cutoff-comparison} with $y=P_{\le K}u_0$ and $A=A_K$,
driven by the same Brownian motions as $u_K^N$.
Since $\Phi_{A_K}(t,v_K)=1$ for all $t\ge0$, the deterministic cutoff
solution is $Z=v_K$. Lemma~\ref{lem:agresti-cutoff} therefore gives
\[
 \|V_K^N-v_K\|_{L^6(D_\infty)}
 \longrightarrow 0 \quad\text{in probability as }N\to\infty .
\]

Define the stopping time
\[
 \zeta:=\inf\{t>0:\|V_K^N\|_{L^6(D_t)}\ge A_K\},
 \qquad \inf\varnothing=\infty .
\]
If $\zeta<\infty$, then $\|V_K^N\|_{L^6(D_\infty)}\ge A_K$.
By the triangle inequality,
\[
 \mathbb P\{\zeta<\infty\}
 \le\mathbb P\bigl\{\|V_K^N-v_K\|_{L^6(D_\infty)}\ge1\bigr\}
 \longrightarrow0 .
\]

To pass from $L^6$ to $L^5$ on the half-line, we first bound both
solutions in $L^2(D_\infty)$ uniformly in $N$. Since $V_K^N$ and $v_K$
have spatial mean zero, Poincar\'e's inequality and the energy bounds
\eqref{eq:cutoff-energy} and \eqref{eq:det-comparison-dissipation} give,
for some $\lambda>0$,
\[
 \begin{aligned}
 \|V_K^N\|_{L^2(D_\infty)}^2&\le (2\lambda)^{-1}\|P_{\le K}u_0\|_2^2,\\
 \|v_K\|_{L^2(D_\infty)}^2&\le (2\nu\lambda)^{-1}\|P_{\le K}u_0\|_2^2 .
 \end{aligned}
\]
Hence, by interpolation,
\begin{equation}\label{eq:cutoff-interpolation}
 \begin{aligned}
 \|V_K^N-v_K\|_{L^5(D_\infty)}
 &\le \|V_K^N-v_K\|_{L^2(D_\infty)}^{1/10}
       \|V_K^N-v_K\|_{L^6(D_\infty)}^{9/10}\\
 &\le (C\|P_{\le K}u_0\|_2)^{1/10}\|V_K^N-v_K\|_{L^6(D_\infty)}^{9/10}.
 \end{aligned}
\end{equation}
Thus $\|V_K^N-v_K\|_{L^5(D_\infty)}\to0$ in probability.

We next compare $V_K^N$ and $u_K^N$ before the cutoff acts.
Write $\tau=\tau_N(P_{\le K}u_0)$ and $w=V_K^N-u_K^N$.
On $[0,\zeta\wedge\tau)$, both velocities solve \eqref{eq:ns} and
belong locally to $L^2_tH^1_x\cap L^5_{t,x}$. Their convection tensors
are therefore locally square integrable, so the variational It\^o formula
applies to $\|w\|_2^2$ after localization.
Since $w$ has spatial mean zero, Sobolev interpolation gives
\[
 \|w\|_{10/3}\le \|w\|_2^{2/5}\|w\|_6^{3/5}
 \le C\|w\|_2^{2/5}\|\nabla w\|_2^{3/5}.
\]
The transport terms cancel by skew-symmetry, and incompressibility gives
$\big((V_K^N\cdot\nabla)w,w\big)_2=0$. Thus, for almost every
$t<\zeta\wedge\tau$,
\[
 \begin{aligned}
 \tfrac12\frac{d}{dt}\|w\|_2^2+\|\nabla w\|_2^2
 &=\int_{\mathbb T^3}(w\cdot\nabla)w\cdot u_K^N\,dx\\
 &\le \|u_K^N\|_5\,\|w\|_{10/3}\,\|\nabla w\|_2\\
 &\le C\|u_K^N\|_5\,\|w\|_2^{2/5}\|\nabla w\|_2^{8/5}\\
 &\le \tfrac12\|\nabla w\|_2^2+C\|u_K^N\|_5^5\|w\|_2^2 .
 \end{aligned}
\]
The last step uses Young's inequality with exponents $5/4$ and $5$.
Since $w(0)=0$ and $\|u_K^N(t)\|_5^5$ is locally integrable on $[0,\tau)$,
Gronwall's inequality gives $V_K^N=u_K^N$ on $[0,\zeta\wedge\tau)$.

On $\{\zeta=\infty\}$, we have $\|V_K^N\|_{L^6(D_\infty)}\le A_K$.
Thus \eqref{eq:cutoff-interpolation} and \eqref{eq:det-5} give
\[
 \|u_K^N\|_{L^5(D_\tau)}
 \le \|V_K^N\|_{L^5(D_\infty)}
 \le B+\|V_K^N-v_K\|_{L^5(D_\infty)}<\infty .
\]
By Proposition~\ref{prop:serrin}, $\tau=\infty$ and $u_K^N=V_K^N$
$\mathbb P$-a.s.\ on $\{\zeta=\infty\}$. Hence, for every $\delta>0$,
\[
 \begin{aligned}
 &\mathbb P\bigl\{\tau=\infty,\ \|u_K^N-v_K\|_{L^5(D_\infty)}<\delta\bigr\}\\
 \ge{}&1-\mathbb P\{\zeta<\infty\}
       -\mathbb P\bigl\{\|V_K^N-v_K\|_{L^5(D_\infty)}\ge\delta\bigr\}
 \longrightarrow 1 .
 \end{aligned}
\]
Taking $\delta=1$ in \eqref{eq:smooth-good} and using \eqref{eq:det-5}
gives \eqref{eq:smooth-good-overview}.
\end{proof}

\begin{proof}[Proof of Theorem~\ref{thm:nonlinear}]
Choose $\mu=\mu(M)>0$ so that $1+3\mu/5\ge c_*M$ as in
Lemma~\ref{lem:det-comparison}, and set $\Lambda=2(B+1)$ with $B$ from
\eqref{eq:det-5}. For fixed $N$ and $K$, let $u^N$ and $u_K^N$ be the
maximal local strong solutions of \eqref{eq:ns} driven by the same
Brownian motions $(W^j)_j$, with $u^N(0)=u_0$ and $u_K^N(0)=P_{\le K}u_0$.
The stopping time in Lemma~\ref{lem:stopped-stability} for this pair is
\[
 \rho=\inf\bigl\{0<t<\tau_N(u_0)\wedge\tau_N(P_{\le K}u_0):
 \max\{\|u^N\|_{L^5(D_t)},\|u_K^N\|_{L^5(D_t)}\}\ge \Lambda\bigr\}.
\]
On $\Omega_{K,N}^{\mathrm{glob}}\cap\{\tau_N(u_0)<\infty\}$, we have
$\|u_K^N\|_{L^5(D_\infty)}\le B+1<\Lambda$, while Proposition~\ref{prop:serrin}
implies that $\|u^N\|_{L^5(D_t)}$ reaches $\Lambda$ before $\tau_N(u_0)$. Hence
\[
 \|u^N-u_K^N\|_{L^5(D_\rho)}
 \ge \|u^N\|_{L^5(D_\rho)}-\|u_K^N\|_{L^5(D_\rho)}
 \ge \Lambda-(B+1)=\Lambda/2 .
\]
Markov's inequality and Lemma~\ref{lem:stopped-stability} give
\begin{align}
 \mathbb{P}\{\tau_N(u_0)<\infty\}
 &\le \mathbb{P}(\Omega\setminus\Omega_{K,N}^{\mathrm{glob}})
      +\mathbb{P}\bigl\{\|u^N-u_K^N\|_{L^5(D_\rho)}\ge \Lambda/2\bigr\}\notag\\
 &\le \mathbb{P}(\Omega\setminus\Omega_{K,N}^{\mathrm{glob}})
      +\left(\frac{2}{\Lambda}\right)^5\mathbb{E}\|u^N-u_K^N\|_{L^5(D_\rho)}^5\notag\\
 &\le \mathbb{P}(\Omega\setminus\Omega_{K,N}^{\mathrm{glob}})
      +\left(\frac{2C}{\Lambda}\|u_0-P_{\le K}u_0\|_{H^{1/2}}\right)^5 ,
      \label{eq:finite-shell-blowup}
\end{align}
where the last inequality uses \eqref{eq:stability-ns} with $C=C(\mu,a,\Lambda)$.

Fix $\varepsilon>0$. Since $\Lambda$ and $C$ are independent
of $K$, we may choose $K$ so that the second term in
\eqref{eq:finite-shell-blowup} is less than $\varepsilon/2$.
For this $K$, Lemma~\ref{lem:smooth-global} implies that the first term
is less than $\varepsilon/2$ for all $N\ge N_0(u_0,\varepsilon,\mu,a)$.
This proves \eqref{eq:global-probability}.
\end{proof}

\appendix
\numberwithin{equation}{section}
\section{Variational and strong solutions}\label{app:variational-solutions}

We use the notation and assumptions of Section~\ref{sec:local-lifetimes}.
Following \cite[Definition 3.2]{Agresti+Veraar2024b}, we define variational
solutions of \eqref{eq:ns} through its projected It\^o form
\eqref{eq:ns-variational}.

\begin{definition}[Local variational solution]\label{def:local-variational}
A pair $(u,\tau)$ is a local variational solution of \eqref{eq:ns}
with initial datum $u_0$ if the following hold.
\begin{enumerate}
\item[(i)] The lifetime $\tau$ is a stopping time with $\mathbb{P}(\tau>0)=1$,
and $u$ is progressively measurable on $[0,\tau)$.
\item[(ii)] There exists a sequence of bounded stopping times
$(\lambda_m)$ with $\lambda_m\uparrow\tau$ such that, $\mathbb{P}$-a.s.,
for every $m\ge1$,
\[
 u\in C([0,\lambda_m];H^{1/2}_\sigma)
       \cap L^2(0,\lambda_m;H^{3/2}_\sigma),
 \qquad F(u)\in L^2(0,\lambda_m;H^{-1/2}_\sigma).
\]
\item[(iii)] $\mathbb{P}$-a.s., for every $m\ge1$ and all $0\le t<\lambda_m$,
the following identity holds in $H^{-1/2}_\sigma$.
\[
 u(t)+\int_0^t\mathcal A_N u(s)\,ds
 =u_0+\int_0^t F(u(s))\,ds
   +\sqrt{\mu}\sum_j\int_0^t B_j u(s)\,dW_s^j .
\]
\end{enumerate}
The solution is \emph{unique and maximal} if every local variational
solution $(v,\sigma)$ with the same initial datum and Brownian motions
satisfies, $\mathbb{P}$-a.s., $\sigma\le\tau$ and $v(t)=u(t)$ for all
$0\le t<\sigma$.
\end{definition}

\begin{lemma}\label{lem:solution-equivalence}
$(u,\tau)$ is the unique maximal local strong solution of
\eqref{eq:ns} if and only if it is the unique maximal variational
solution of \eqref{eq:ns}.
\end{lemma}

\begin{proof}
We first show that every local strong solution is a local variational
solution. Let $(v,\sigma)$ be a local strong solution with announcing
sequence $(\sigma_m)$. To verify Definition~\ref{def:local-variational}
with $\lambda_m=\sigma_m$, it suffices to check that
$F(v)\in L^2(0,\sigma_m;H^{-1/2}_\sigma)$ for every $m\ge1$, $\mathbb{P}$-a.s.
For each $m\ge1$, \eqref{eq:convection-bilinear}
with $w=z=v(t)$, Sobolev interpolation and
Definition~\ref{def:local-strong}(iii) give
\[
 \begin{aligned}
 \int_0^{\sigma_m}\|F(v(t))\|_{H^{-1/2}}^2\,dt
 &\le C\int_0^{\sigma_m}\|v(t)\|_{H^1}^4\,dt\\
 &\le C\sup_{0\le t\le\sigma_m}\|v(t)\|_{H^{1/2}}^2
       \int_0^{\sigma_m}\|v(t)\|_{H^{3/2}}^2\,dt<\infty,
       \qquad \mathbb{P}\text{-a.s.}
 \end{aligned}
\]
Thus $(v,\sigma)$ is a local variational solution.

By \eqref{eq:coercivity}, \eqref{eq:nonlinear-lipschitz} and
\cite[Theorem 3.3]{Agresti+Veraar2024b}, equation~\eqref{eq:ns} admits
a unique maximal variational solution $(u,\tau)$.
We claim that the localizing sequence $(\lambda_m)$ in
Definition~\ref{def:local-variational}(ii) announces $\tau$. Set
\[
 E(t)=\sup_{0\le s\le t}\|u(s)\|_{H^{1/2}}^2
       +\int_0^t\|u(s)\|_{H^{3/2}}^2\,ds,\qquad 0\le t<\tau.
\]
By Definition~\ref{def:local-variational}(ii), $E$ is bounded on each
$[0,\lambda_m)$. By the blow-up criterion in
\cite[Theorem 3.3]{Agresti+Veraar2024b}, $E(t)\to\infty$ as $t\uparrow\tau$
on $\{\tau<\infty\}$, $\mathbb{P}$-a.s. Since each $\lambda_m$ is
bounded, it follows that $\lambda_m<\tau$ for every $m$, $\mathbb{P}$-a.s.

The variational identity holds on $\bigcup_n[0,\lambda_n)=[0,\tau)$
and hence on each $[0,\lambda_m]$. Thus $(u,\tau)$ satisfies
Definition~\ref{def:local-strong} with $\tau_m=\lambda_m$.
Uniqueness and maximality follow since every local strong solution
is a local variational solution.
\end{proof}

\section*{Acknowledgements and disclosure of AI use}
I thank Professor Zdzis{\l}aw Brze\'zniak for suggesting that I investigate
whether Agresti's result on global existence with high probability
\cite{Agresti2026} extends to the critical space
$H^{1/2}_\sigma(\mathbb T^3)$. My aim in this note is to establish
this extension for each fixed initial velocity.

An AI assistant proposed the central idea of the proof, namely to derive
the critical $L^5$ estimate for the stochastic Stokes equation by
interpolating a rescaled subcritical estimate with the energy bound.
I also used AI to help draft and edit the manuscript.

This is a working draft. I am continuing to refine both the results and
the exposition. Before submission, I will discuss the proof with
Professor Zdzis{\l}aw Brze\'zniak and then revise it to explain more
clearly how the idea proposed by the AI assistant leads to the critical
$L^5$ estimate.

\end{document}